\documentclass[11pt,a4paper]{article}
\usepackage[T1]{fontenc}
\usepackage{lmodern,amsmath,amssymb,amsthm,mathtools,booktabs,microtype}
\usepackage[left=28mm,right=28mm,top=27mm,bottom=26mm]{geometry}
\usepackage{xcolor,titlesec,needspace}
\definecolor{ink}{HTML}{122F47}
\definecolor{accent}{HTML}{00615E}
\usepackage[colorlinks=true,linkcolor=accent,citecolor=accent,urlcolor=accent,
pdfkeywords={permutation patterns, differential transcendence, Lambert series, Borel summation},
pdftitle={Pattern-avoiding permutations and differential transcendence},
pdfsubject={Restricted containers, directional summation and root-of-unity residues}]{hyperref}
\ifdefined\BlindReview
  \hypersetup{pdfauthor={}}
\else
  \hypersetup{pdfauthor={Rong-Hua Wang and Michael X.X. Zhong}}
\fi
\ifdefined\pdfgentounicode
  \input glyphtounicode.tex
  \ifdefined\pdfinterwordspaceon\pdfinterwordspaceon\fi
\fi
\DisableLigatures[f]{encoding=T1}
\ifdefined\pdfliteral
  \ExplSyntaxOn
  \cs_new_protected:Npn \CopyFormula #1
    {
      \group_begin:
      \tl_set:Nx \l_tmpa_tl { \tl_to_str:n {#1} }
      \regex_replace_all:nnN { \x20+ ([^A-Za-z]) } { \1 } \l_tmpa_tl
      \tl_trim_spaces:N \l_tmpa_tl
      \pdfliteral direct { /Span~ <<~/ActualText~(\pdfescapestring{\l_tmpa_tl})~>>~BDC }
      \group_end:
      #1
      \pdfliteral direct { EMC }
    }
  \ExplSyntaxOff
\else
  \newcommand{\CopyFormula}[1]{#1}
\fi

\newtheorem{theorem}{Theorem}

\newtheorem{lemma}{Lemma}[section]
\newtheorem{prop}[lemma]{Proposition}
\newcommand{\Av}{\operatorname{Av}}
\newcommand{\C}{\mathbb C}
\newcommand{\Q}{\mathbb Q}
\newcommand{\K}{\mathcal K}
\newcommand{\LL}{\mathcal L}
\newcommand{\M}{\mathcal M}

\newcommand{\I}{\mathcal I}
\newcommand{\hY}{\widehat Y}

\newcommand{\ii}{\mathrm i}
\newcommand{\ord}{\operatorname{ord}}
\newcommand{\zs}{z_*}
\newcommand{\topic}[1]{\par\medskip\noindent{\itshape #1}\enspace}
\titleformat{\section}{\sffamily\Large\bfseries\color{ink}}{\thesection}{.8em}{}
\titlespacing*{\section}{0pt}{13pt plus 3pt minus 2pt}{6pt plus 1pt}
\newcommand{\F}{{F_D}}
\newcommand{\G}{{F_C}}
\newcommand{\A}{\mathcal A}
\newcommand{\e}{\mathrm e}
\titleformat{\subsection}{\normalsize\bfseries\color{ink}}{\thesubsection}{.65em}{}
\titlespacing*{\subsection}{0pt}{12pt plus 2pt minus 2pt}{5pt plus 1pt}
\allowdisplaybreaks[2]
\begin{document}
\pdfbookmark[0]{Pattern-avoiding permutations and differential transcendence}{paper}
\begingroup
\centering
{\sffamily\bfseries\fontsize{18}{22}\selectfont\color{ink}
Pattern-avoiding permutations and\\[2pt]differential transcendence\par}
\ifdefined\BlindReview
\else
\vspace{12pt}
{\large\bfseries Rong-Hua Wang\textsuperscript{1}\qquad
Michael X.X. Zhong\textsuperscript{2}\par}
\vspace{5pt}
{\small
\textsuperscript{1}School of Mathematical Sciences, Tiangong University,\\
Tianjin 300387, PR China\\[-1pt]
\href{mailto:wangronghua@tiangong.edu.cn}{\texttt{wangronghua@tiangong.edu.cn}}\par
\vspace{3pt}
\textsuperscript{2}School of Mathematical Sciences, Tianjin University of Technology,\\
Tianjin 300384, PR China\\[-1pt]
\href{mailto:zhong.m@tjut.edu.cn}{\texttt{zhong.m@tjut.edu.cn}}\par}
\fi
\endgroup
\vspace{10pt}

\noindent\textbf{Abstract.}
A permutation avoids a pattern if no subsequence of its entries has
the same relative order as that pattern. We prove that the ordinary
generating functions for permutations avoiding $\{4123,4231,4312\}$ and
$\{4123,4312\}$ are differentially transcendental. These results
settle Conjecture~5.3 and the second case of Conjecture~5.4 of
Albert, Homberger, Pantone, Shar and Vatter, respectively. For
$\{4123,4231\}$ we give an alternative proof of Nistal's result
on the first case of Conjecture~5.4. For the two pairs, we bound the number of distinct
leading exponential rates in differences of directional sums by
the order of any algebraic differential equation. For the three
forbidden patterns, a residue argument gives a general theorem
on Ramanujan's entire function $\CopyFormula{\mathcal{A}_q}$. The quotient
$\CopyFormula{\mathcal{A}_q(q^\sigma x(q))/\mathcal{A}_q(x(q))}$ is differentially transcendental
in the base $q$ whenever $x$ is meromorphic with a pole of order at least two
at $1$ and $\sigma$ is a nonzero complex constant.


\section{Introduction}\label{sec:intro}
In Knuth's analysis of sorting with a single stack \cite{knuth},
the obstruction to sorting a permutation is the presence of three
entries in the relative order $231$. They need not be adjacent.
For example, the first, third and fourth entries of $3142$ are
$3,4,2$, so $3142$ contains $231$. The permutations that avoid
$231$ are counted by the Catalan numbers. How much can the answer
change when we change the forbidden pattern?

More generally, a permutation $\CopyFormula{\pi=\pi_1\cdots\pi_n}$ \emph{contains}
a pattern $\CopyFormula{\tau=\tau_1\cdots\tau_k}$ if there are indices
$\CopyFormula{i_1<\cdots<i_k}$ such that $\CopyFormula{\pi_{i_a}<\pi_{i_b}}$ precisely when
$\CopyFormula{\tau_a<\tau_b}$ for all $a,b$. Otherwise $\pi$ \emph{avoids} $\tau$.
We write $\Av(E)$ for the class of permutations avoiding every
pattern in $E$, and $\CopyFormula{\operatorname{Av}_n(E)}$ for its members of length $n$.
Omitting braces around lists of patterns, we study the ordinary
generating function
\[
 \CopyFormula{F_E(z)=\sum_{n\ge0}|\operatorname{Av}_n(E)|z^n ,}
\]
including the empty permutation. The minimal excluded patterns form
the basis of the class. For nonempty $E$ the series converges near
zero by the theorem of Marcus and Tardos \cite{mt}.

For a single forbidden pattern of length three the answer is always
the same. Each of the six choices gives the Catalan numbers.
Simion and Schmidt \cite{ss} went on to enumerate the avoiders
of every subset of the six. B\'ona \cite[Chs.~4--5]{bona}
surveys these early results.

For a single increasing pattern of any fixed length, Gessel
\cite{gessel} proved that the counts are P-recursive, that is, they
satisfy a nontrivial linear recurrence with polynomial coefficients
for all sufficiently large indices. Equivalently, $F_E$ is D-finite,
meaning that it satisfies a nontrivial homogeneous linear differential
equation over $\C(z)$ \cite[Theorem~1.5]{stanley}. Gessel
\cite[Section~10]{gessel} went on to ask about more general
restrictions on subsequences. Noonan and Zeilberger
\cite[p.~382]{nz} conjectured P-recursiveness for every finite basis.
Garrabrant and Pak \cite[Theorem~1.2]{gp} disproved the conjecture.
By encoding two-stack automata they produced two sets of patterns of
length $80$, at least one of which has a non-P-recursive enumeration.

Could a nonlinear differential equation still exist? A series
$F$ is \emph{differentially algebraic} (DA) if
\[
 \CopyFormula{P(F,F',\ldots,F^{(m)})=0,\qquad 0\ne P\in\mathbb{C}(z)[Y_0,\ldots,Y_m],}
\]
for some $m\ge0$, and \emph{differentially transcendental} otherwise.
The order is the largest derivative index occurring in $P$.
We use this terminology over other differential fields as well.
Pak \cite[after Theorem~2.21]{pak} announced joint work with Garrabrant
giving differential transcendence for patterns of length $80$.
The cited item~[67] is listed there as work in preparation.
Brignall and Vatter \cite[Theorem~1.1]{bv} proved that well-quasi-ordered permutation
classes have uncountably many distinct enumerations, yielding
differentially transcendental series by cardinality. This still
leaves us looking for a concrete, small finite basis.

There is a natural place to start. A forbidden pattern of length at
most two leaves at most one permutation of each length, with allowed
lengths forming an initial interval. A forbidden pattern of length
three places the class, up to symmetry, inside $\Av(312)$ or $\Av(321)$.
Both have algebraic Catalan series. For $\Av(132)$, the complement
of $\Av(312)$, Mansour and Vainshtein \cite[Theorem~2.1]{mv} proved
rationality when one further $132$-avoiding pattern is forbidden.
Albert and Atkinson \cite[Example~2]{aa} extended this to all proper
subclasses. For $\Av(321)$, Albert, Brignall, Ru\v skuc and Vatter
\cite[Theorem~1.1]{rat} proved rationality for every finitely based
proper subclass. Thus in a finite basis giving
differential transcendence every pattern must have length at least four.

At length four, the restricted containers of Albert, Homberger,
Pantone, Shar and Vatter \cite[Sections~5.1--5.2]{albert} led to
concrete conjectures about the three bases
\[
 \CopyFormula{A=\{4123,4231\},\quad C=\{4123,4312\},\quad D=\{4123,4231,4312\}.}
\]
The corresponding sequences are A165542, A165545 and A257562
\cite{oeis}. Complementing each value $i$ to $n+1-i$ gives the
equivalent descriptions $\Av(1324,1432)$, $\Av(1243,1432)$ and
$\Av(1243,1324,1432)$, respectively. In this notation all three
appear in the enumeration problem posed by Bousquet-M\'elou
\cite[p.~287]{bmost}.

The effect of forbidding one more pattern is particularly striking
for $D$. Stanley conjectured and Kremer \cite[Proposition~11]{kremer}
proved that the large Schr\"oder numbers count $\Av(4231,4312)$
up to an index shift. As Vatter
\cite[discussion following Conjecture~5.8]{vatter} observes,
forbidding $4123$ as well takes us from this algebraic case to
$\Av(4123,4231,4312)$, for which even $5000$ terms revealed no
algebraic differential equation \cite[Section~5.1]{albert}.
Pantone \cite[pp.~299--302]{bmp} reported joint work with
Bousquet-M\'elou and Bouvel giving a functional equation and a
univariate expression for this class. Zinn-Justin
\cite[Theorems~1.1 and~1.2]{zinn} subsequently proved
non-D-finiteness and coefficient asymptotics for $D$ and $C$.
His analysis brings in Ramanujan functions for $D$ and a
two-sheeted continuation for $C$.

The step from linear to nonlinear equations requires more information.
Infinitely many poles rule out D-finiteness, yet $\tan z$ has
infinitely many poles and satisfies $y'=1+y^2$. The case of $A$
illustrates how this difficulty can be overcome. Bevan
\cite[Theorem~11.1]{bevan} derived a functional equation for the
connected permutations in $\Av(1324,1432)$. A Lambert quotient for
the full series appears in the Lean development of
\texttt{namgnal} \cite{lean}. In a recent preprint, Nistal
\cite[Theorem~1]{nistal} derives an equivalent quotient from
Bevan's recurrence and proves differential transcendence by studying
the growth of derivatives at roots of unity on a smooth boundary arc.
We give a different proof for $A$ that applies also to $C$.

\begin{theorem}[Case $A$ also proved by Nistal {\cite[Theorem~1]{nistal}}]\label{main}
The ordinary generating functions of $\Av(4123,4231,4312)$,
$\Av(4123,4312)$ and $\Av(4123,4231)$ are each
differentially transcendental over $\C(z)$.
\end{theorem}

The assertions for $D$ and $C$ answer Conjecture~5.3 and the
second part of Conjecture~5.4 of \cite{albert}, respectively.
The assertion for $A$ answers the first part of Conjecture~5.4.
The remaining pair $\{4231,4321\}$ lies outside our argument.
The pairs $A,C$ attain the minimum total length of eight among
finite bases of size at least two giving differential transcendence.

What do the three proofs have in common? Each uses the linear part
of a putative polynomial relation. Section~\ref{sec:returns} derives
the three representations from the same return paths. For $A$ and
$C$, two sums of one formal expansion differ by an exponentially
small term. Its rate must be a root of a polynomial determined by
that linear part. Section~\ref{sec:jumps} finds infinitely many
distinct rates, using the Lambert series for $A$ and the difference
of the two branches for $C$. For $D$, the same linear part can be
tested by a contour integral. Section~\ref{sec:D} isolates its
highest derivative by a residue and proves a general theorem for
quotients of Ramanujan functions.

\section{Return paths and fractional linear substitutions}\label{sec:returns}
We adapt the restricted containers of \cite[Theorem~1.1]{albert}
by grouping all insertions at a new minimum into one step.
In a direct sum $\pi\oplus\rho$, the block $\pi$ precedes and lies
below $\rho$. In a skew sum $\pi\ominus\rho$ it lies above $\rho$.
Standardization replaces values by their ranks. After complementation
our forbidden patterns are $1\oplus\tau$, where the possible tails
$\tau$ for $A,C,D$ are, respectively,
\[
 \CopyFormula{\{321,213\},\qquad \{321,132\},\qquad \{321,213,132\}.}
\]
After each prefix retain, in order, the unread values above the
current minimum (initially $n+1$). Their standardization is the
\emph{state}. It must avoid the indicated tails, since the minimum
could precede any such occurrence. Conversely, cutting just after
the first entry of a forbidden occurrence detects a forbidden tail.

Reading one entry either deletes the first pending value or lowers
the minimum by $k+1$, inserting $k$ pending values successively as
new least entries. A gap is legal if the resulting state avoids
the tails. All intermediate insertions are legal since their states
are subpatterns of the final one. Removing the $k$ smallest entries
in increasing order recovers the insertions. On a path of length $n$
from empty to empty the insertion and deletion counts agree. Hence
the drops sum to $n$, determining all minima and inserted values.
Reading off the deletions now recovers the permutation uniquely.

Give each step weight $z$, including all insertions in a drop.
Let $X_f$ count paths from $f$ to $\varnothing$, allowing intermediate
visits to $\varnothing$. Then $X_{\varnothing}=F_E$. Let $Y_f$ also
allow an initial string of single legal insertions of weight one.
On state-indexed families let $D_0$ evaluate at the state after
deletion (zero at $\varnothing$), and let $J$ sum over single legal
insertions. Splitting off the first move gives
\begin{equation}\label{ret}
 \CopyFormula{X=\mathbf1_{\varnothing}+zD_0 X+zY,\qquad Y=X+JY,}
\end{equation}
where $\mathbf1_{\varnothing}$ is supported at the empty state with
value one. Since all pending entries must be deleted, the number of
insertions at degree $n$ is at most $n-|f|$. Thus both counts are
finite coefficientwise and $O(z^{|f|})$. These bounds give uniqueness
by induction on degree, using descending state size for $Y$.

We work formally at the origin unless otherwise indicated. Each
substitution below becomes a dilation in a coordinate defined by its
two fixed points. The parameters for $A$ are local to
Sections~\ref{sec:lambert} and~\ref{sec:borel}.

\subsection{A Lambert series for \texorpdfstring{$\Av(4123,4231)$}{Av(4123,4231)}}\label{sec:lambert}
For A165542, \texttt{perturbedmuffin} \cite{red} gave a
generating-tree reduction. The Lambert quotient used by
\texttt{namgnal} \cite{lean} for a formal non-P-recursiveness
statement is also recorded in \cite[Section~1.2]{nistal}.
We derive it directly from \eqref{ret} to fix the local parameters
used in Section~\ref{sec:borel}.

Write $F=F_A$ and $I_0=\varnothing$.
The pending permutations avoid $213$ and $321$.
A skew cut splits a permutation into two nonempty blocks, with every
value in the first block larger than every value in the second. In a $213$-avoider, every entry preceding the
minimum exceeds every entry following it. Splitting at all skew cuts
therefore gives components each beginning with its minimum. Regard
these components as ordered rooted trees, with the remaining entries
of a component forming its forest of children. The construction is
reversible since skew sums and prepending a minimum preserve avoidance
of $213$.

The longest decreasing subsequence has length equal to the number
of leaves. Lengths add under skew sum, and prepending a minimum to
a nonempty forest preserves this length. Hence there are at most two
leaves. With $\iota_m=12\cdots m$, the possibilities are
\[
 \CopyFormula{I_m=\iota_m\quad(m\ge0),\qquad
 W_{r,b,c}=\iota_r\oplus(\iota_b\ominus\iota_c)
       \quad(r\ge0,\,b,c\ge1).}
\]
Indeed, two trees must both be chains. In a single tree with two leaves
the common initial chain ends at the unique branching vertex. We write
$U_{b,c}=W_{0,b,c}$ and use the boundary convention $U_{0,c}=I_c$.

A legal insertion makes a suffix of whole trees the children of a new root.
The suffix may be empty. This follows from the skew cut forced at
the inserted minimum. Keeping at most two leaves gives exactly
\begin{center}
\begin{tabular}{@{}lll@{}}
\toprule
Source & $D_0$ & Successors under $J$\\
\midrule
$I_0$ & unavailable & $I_1$\\
$I_m$, $m\ge1$ & $I_{m-1}$ & $I_{m+1},\,U_{m,1}$\\
$U_{b,c}$ & $U_{b-1,c}$ & $U_{b,c+1},\,W_{1,b,c}$\\
$W_{r,b,c}$, $r\ge1$ & $W_{r-1,b,c}$ & $W_{r+1,b,c}$\\
\bottomrule
\end{tabular}
\end{center}
Put
\[
 \CopyFormula{a=\frac{1-\sqrt{1-4z}}2,\qquad d=1-a,\qquad z=ad,\qquad
 x_m=X_{I_m},\quad y_{b,c}=X_{U_{b,c}},\quad y_{0,c}=x_c.}
\]
The last row of the table has solution
$X_{W_{r,b,c}}=a^r y_{b,c}$ and $Y_{W_{r,b,c}}=a^r y_{b,c}/d$
for $r\ge1$, by substitution and uniqueness with the boundary at $r=0$.
Thus $Y_{U_{b,c}}=y_{b,c}/d+Y_{U_{b,c+1}}$ and
\begin{equation}\label{y}
 \CopyFormula{y_{b,c}=z y_{b-1,c}+\frac zd\sum_{j\ge c}y_{b,j}
                       \qquad(b,c\ge1).}
\end{equation}
Use $zY_{I_m}=x_m-zx_{m-1}$ for $m\ge1$ and
$Y_{I_0}=x_0+Y_{I_1}$. The first two rows give
\begin{equation}\label{x}
 \CopyFormula{x_0-x_1=1,\qquad
 x_m-x_{m+1}-zx_{m-1}=y_{m,1}-z y_{m-1,1}\quad(m\ge1).}
\end{equation}
Conversely, with $x_m=O(z^m)$ and $y_{b,c}=O(z^{b+c})$, these
equations recover \eqref{ret} by the same formulas for $Y$.
Indeed \eqref{x} gives $x_m-zx_{m-1}=O(z^{m+1})$, as required
after division by $z$.

We solve \eqref{y}--\eqref{x} by a continuous $\Q[[z]]$-linear
functional $\LL:\Q[[z,t]]\to\Q[[z]]$, with the $(z,t)$-adic and
$z$-adic topologies. We use $\Q((z))$ for formal Laurent series
and call the least exponent of a nonzero term the order. The ansatz
\[
 \CopyFormula{x_m=\mathcal{L}(t^m),\qquad y_{b,c}=\mathcal{L}(k(t)^b t^c)}
\]
turns \eqref{y} into an identity if $k=z+(z/d)k/(1-t)$. Hence
\[
 \CopyFormula{k(t)=\frac{z(1-t)}{d-t}.}
\]
Let $u,v$ be its fixed points with $u(0)=0$, $v(0)=1$. They satisfy
$u+v=d+z=1-a^2$ and $uv=z$. Introduce
\begin{equation}\label{parameters}
 \CopyFormula{q=\frac{d-v}{d-u},\qquad w=\frac uv,\qquad
 R=\frac d{d-u},\qquad s_0=wq,\qquad T(s)=\frac{u-vs}{1-s}.}
\end{equation}
The cross ratio conjugates $k$ to a dilation. Direct calculation gives
\begin{equation}\label{conj}
 \CopyFormula{k(T(s))=T(qs),\quad T(s_0)=k(0)=a,\quad
 d-T(s)=(d-u)\frac{1-qs}{1-s}.}
\end{equation}

As in \cite[Section~1.2]{nistal}, the dilation leads to Lambert
denominators. The next functional inverts a weighted substitution in this coordinate.
We write $[s^j]$ for coefficient extraction, and similarly for
other variables.
\begin{lemma}\label{functional}
For $g\in\Q[[z,t]]$, suppressing $z$ in the arguments, set
\[
 \CopyFormula{\mathcal{M}(g)=\sum_{j\ge0}\frac{s_0^j}{1-Rq^j}\,
     [s^j]\frac{g(T(s))}{1-qs}.}
\]
The sum converges in $\Q((z))$, and $\LL(g)=\M(g)/\M(1-t)$ sends the
ideal $(z,t)^m$ into $z^m\Q[[z]]$. Moreover
\begin{equation}\label{identity}
 \CopyFormula{\mathcal{M}(g(t))-\mathcal{M}\left(\frac{d}{d-k(t)}g(k(t))\right)
       =\frac{g(a)}{1-qs_0}.}
\end{equation}
\end{lemma}
\begin{proof}
The quadratic equation for the fixed points gives $u=z+O(z^2)$, $w=z+O(z^2)$, $R=1+z+O(z^2)$ and
$q=O(z^2)$ since $d-v=u-z=u(1-v)$. Only $j=0$ gives a denominator
of positive order. Its contribution to $\M(1-t)$ is $-1/z+O(1)$.
For $g\in(z,t)^m$ the extracted coefficient has order at least
$\max(m-j,0)$ because $T(s)\in(z,s)$. Since $s_0=O(z^3)$, these
bounds imply convergence, the order assertion and continuity of $\LL$.

By \eqref{conj}, $d/(d-k(T(s)))=R(1-qs)/(1-q^2s)$.
After the change $T$, the weighted substitution sends
$g(T(s))/(1-qs)$ to $R\,g(T(qs))/(1-q^2s)$. Thus the coefficient
of $s^j$ is multiplied by $Rq^j$. Subtracting cancels the
denominators, leaving evaluation at $s=s_0$.
\end{proof}

\begin{prop}[Lambert quotient, \texttt{namgnal} {\cite{lean}} and Nistal {\cite[Section~1]{nistal}}]\label{lambert}
With the parameters of \eqref{parameters}, define
\[
 \CopyFormula{U=\frac{a+q}{d(1-q)},\qquad
 S=\sum_{j\ge0}\frac{w^{j+1}}{1-Rq^j}.}
\]
Then
\begin{equation}\label{formula}
 \CopyFormula{F=1-\frac{dU}{S-(1+a)U}.}
\end{equation}
\end{prop}
\begin{proof}
Use the normalized $\LL$ from Lemma~\ref{functional} in the ansatz.
The order bounds hold because $k(t)\in(z,t)$. Continuity and the
defining identity for $k$ prove \eqref{y}, and $\LL(1-t)=1$ gives
the first equality of \eqref{x}.

For $m\ge1$, take $g_m(t)=t^{m-1}(t-t^2-z)$, so $g_m(a)=0$.
The identities
\[
 \CopyFormula{t-t^2-z=(t-a)(d-t),\qquad d(k(t)-a)=t(k(t)-z)}
\]
give
\[
 \CopyFormula{\frac d{d-k(t)}g_m(k(t))=t\,k(t)^{m-1}(k(t)-z).}
\]
Equation \eqref{identity}, divided by $\M(1-t)$, is precisely the
remaining equality in \eqref{x}. The reconstruction following
\eqref{x} yields $F=x_0=\M(1)/\M(1-t)$.

For $i=0,1,2$ write $\mathcal S_i=\sum_{j\ge0}(wq^i)^j/(1-Rq^j)$.
By \eqref{conj}, $\M(1)=\mathcal S_2$ and $\M(d-t)=(d-u)\mathcal S_1$.
The identity $\mathcal S_i-R\mathcal S_{i+1}=1/(1-wq^i)$ for $i=0,1$ gives
\[
 \CopyFormula{\mathcal{M}(1-t)=\mathcal S_2+\frac{d-u}{1-wq},\qquad
 S=w\mathcal S_0=wR^2\mathcal S_2+\frac w{1-w}+\frac{wR}{1-wq}.}
\]
Since $u+v=d(1+a)$, equation \eqref{parameters} implies
\begin{equation}\label{translate}
 \CopyFormula{u=\frac{d(a+q)}{1+q},\qquad v=\frac{d(1+aq)}{1+q},
 \qquad w=\frac{a+q}{1+aq},\qquad R=\frac{1+q}{d}.}
\end{equation}
Thus $w/(1-w)=wR/(1-wq)=U$.
Multiplication by $wR^2$ turns $\M(1)$ and $\M(1-t)$ into
$S-2U$ and $S-(1+a)U$, respectively. Their quotient gives
\eqref{formula}.
\end{proof}

For comparison, the parameters $c,a,p,s$ in
\cite[eqs.~(1)--(2)]{nistal} are $a,R,1/v,1/u$ in our notation.
Indeed $(1-q)/(1+q)=(v-u)/d^2=\sqrt{1-4a^2/d^3}$ near zero.
Thus $\eta=wq^2$, $\Lambda=\mathcal S_2$ and
$K=dv/(1-q^2)=(d-u)/(1-wq)$ in that paper. This gives the same
quotient $\mathcal S_2/(\mathcal S_2+K)$ and the Lambert normalization
of \cite{lean}. The $j=0$ term in $S$ is regular at the origin
since $w/(1-R)=-d/(1+aq)$.

\subsection{A common substitution for \texorpdfstring{$\Av(4123,4312)$ and $\Av(4123,4231,4312)$}{Av(4123,4312) and Av(4123,4231,4312)}}\label{sec:airy}
The three-pattern transitions can also be read from the container
rules in \cite[Proposition~5.1]{albert} after complementation and
grouping insertions. We keep $I_m=12\cdots m$ and put $V_{b,c,l}=(I_b\ominus I_c)\oplus I_l$ for $b,c\ge1$ and
$l\ge0$, with $V_{0,c,l}=I_{c+l}$. In a permutation avoiding $132$ and $321$, the entries before the maximum exceed
those after it. If the latter block is nonempty, each block must be
increasing to avoid $321$. Otherwise strip the final maximum and
repeat. This gives exactly $I_m$ and $V_{b,c,l}$. For $D$ the extra
tail $213$ forces $l=0$.

From $I_m$ a single insertion gives $I_{m+1}$ or $V_{j,1,m-j}$,
$1\le j\le m$, subject to the restriction on $l$. From $V_{b,c,l}$
it gives just $V_{b,c+1,l}$. Indeed the entries preceding the new
minimum and those following it must each be increasing, which forces
the cut at the descent. Conversely the new configuration at that cut
is $V_{b,c+1,l}$, which is legal. The allowed insertions for $D$ preserve
$213$-avoidance. Deletion reduces $m$ or $b$ by one.

Let $x_m=X_{I_m}$ and write $L(t^m)=x_m$ for the linear functional
of the model in use. Thus $L(1)$ is the required series. We extend $L$
coefficientwise to power series in $z,t$ using $x_m=O(z^m)$.
Use the notation
\[
 \CopyFormula{k(t)=\frac{z(1-t)}{1-z-t},\qquad p(t)=t(1-t)-z.}
\]
Writing $y_{b,c,l}=X_{V_{b,c,l}}$, the return equation gives
\[
 \CopyFormula{y_{b,c,l}=z y_{b-1,c,l}+z\sum_{a\ge c} y_{b,a,l},
 \qquad y_{b,c,l}=L\big(k(t)^b t^{c+l}\big).}
\]
The second formula follows by substitution and uniqueness, since
$k=z+zk/(1-t)$. At $I_0$ one has $x_0-x_1=1$. For $m\ge1$,
use $Y_{I_m}=x_m+Y_{I_{m+1}}+\sum_j Y_{V_{j,1,m-j}}$
in $x_m=zx_{m-1}+zY_{I_m}$. Substituting
$zY_{I_{m+1}}=x_{m+1}-zx_m$ and summing the successive insertions
from $V_{j,1,m-j}$ gives
\[
 \CopyFormula{x_m-x_{m+1}-zx_{m-1}
   =L\left(\frac{zt}{1-t}\sum_j k(t)^j t^{m-j}\right).}
\]
The sum runs over $j=m$ for $D$ and $1\le j\le m$ for $C$.
For the second sum use
$\sum_{j=1}^m k^j t^{m-j}=k(t^m-k^m)/(t-k)$ with $k=k(t)$.
Taking $g(t)=t^{m-1}$ and extending by continuity and linearity gives $L(1-t)=1$ and
\begin{align}
 \CopyFormula{F_D:\quad L(p g)}&\CopyFormula{=L\big(t(k-z)g(k)\big),}\label{three}\\
 \CopyFormula{F_C:\quad L(p g)}&\CopyFormula{=L\left(\frac{z^2t}{p(t)}
                  \big(tg(t)-k(t)g(k(t))\big)\right).}\label{two}
\end{align}
The divided difference in \eqref{two} is regular since
$t-k(t)=p(t)/(1-z-t)$. In particular no inversion of $p$ in the
ring of formal series is required.

For $C$ and $D$ set
\begin{equation}\label{coord}
 \CopyFormula{z=\frac q{(1+q)^2},\quad Q=q^2,\quad v=\frac1{1+q},\quad u=qv,
 \qquad s=\frac{u-t}{v-t},\quad t=T(s)=v\frac{q-s}{1-s}.}
\end{equation}
Then $s$ has positive $(q,t)$-adic order,
\[
 \CopyFormula{k(T(s))=T(Qs),\quad
 p(T(s))=-v^2(1-q)^2\frac{s}{(1-s)^2},\quad
 1-T(s)=v\frac{1-qs}{1-s}.}
\]
After the change of variable we extend the moment functional $L$
to $\Q[[q,t]]$ by substituting $z=q/(1+q)^2$ in its moments.
It maps $(q,t)^m$ into $q^m\Q[[q]]$. This follows on monomials
and justifies substitution of any series in $s$ of nonnegative
order. A finite common power of $q$ may be cleared when Laurent
coefficients occur.

The coordinate \eqref{coord} is that of Zinn-Justin
\cite[eqs.~(2.12)--(2.15)]{zinn}. With our $q$ as his parameter
and $X=1/(1-t)$, his coordinate $(1+q-X)/(1+q-qX)$ is $s$.
The substitution $k(t)=z(1-t)/(1-z-t)$ above is precisely
$R(t,z)$ in equation~(1) of Pantone's report \cite[p.~301]{bmp}.
That work separates the two occurrences of the size variable before
iteration. Here \eqref{three} gives a recurrence for the moments.

Write $(a;q)_n=\prod_{j=0}^{n-1}(1-aq^j)$ for $n\ge0$, with the
empty product equal to one. For $|q|<1$ the subscript $\infty$
denotes the limit as $n\to\infty$ and a list of arguments denotes
the product of the corresponding factors. Ramanujan's entire function is
\[
 \CopyFormula{\mathcal{A}_q(x)=\sum_{n\ge0}\frac{q^{n^2}(-x)^n}{(q;q)_n}.}
\]
Define
\[
 \CopyFormula{c=\frac{q}{(1+q)(1-q)^2},\qquad
 \lambda=-q^2c.}
\]
\begin{prop}[Zinn-Justin {\cite[Theorem~3.5 and Remark~3.7]{zinn}}, in our variables]\label{airy}
For $z$ as in \eqref{coord},
\[
 \CopyFormula{F_D(z)=\frac{1-w}{v-u w},\qquad
 w=q\left(1-\frac{\mathcal{A}_q(qc)}{\mathcal{A}_q(c)}\right).}
\]
\end{prop}
\begin{proof}
In \eqref{three} put $g(T(s))=(1-s)s^n$ and
$m_n=L(s^n/(1-s))$. Using
$k-z=v^2q^2(1-s)/(1-Qs)$ gives
\begin{equation}\label{mD}
 \CopyFormula{m_{n+1}=\lambda Q^n
 \big(m_n-(1+q^{-1})m_{n+1}+q^{-1}m_{n+2}\big).}
\end{equation}
Once $m_0$ is fixed, the sequence is uniquely determined in
$\C[[q]]$. For each $n\ge0$ all three scalar multipliers on the
right have positive order, so one computes the coefficients of
all $m_{n+1}$ simultaneously by increasing degree. The initial
moment $m_0$ is a unit since $L(1-t)=1$ and $s\in(q,t)$.
A solution proportional to $m_n$ is
$\lambda^n q^{n(n-1)}\A_q(cQ^n)$.
Indeed $\A_q(x)=\A_q(qx)-qx\A_q(Qx)$ by coefficient comparison.
Applying this twice gives
\[
 \CopyFormula{\mathcal{A}_q(x)=(1-(q+q^2)x)\mathcal{A}_q(Qx)-q^5 x^2\mathcal{A}_q(Q^2x),}
\]
as needed in \eqref{mD}. Thus $w=m_1/m_0$ has the stated form.
Finally $m_0-m_1=L(1)$ and $v m_0-u m_1=1$.
\end{proof}

To compare normalizations explicitly, denote the functions $R,S$
of \cite[Remark~3.7]{zinn} by $R_{\rm Z},S_{\rm Z}$. Substituting
$\A_q(c/q)=\A_q(c)-c\A_q(qc)$ in that remark gives
\[
 \CopyFormula{R_{\rm Z}=(1-q)\mathcal{A}_q(c)+\frac{q^2}{1+q}\mathcal{A}_q(qc),\qquad
 S_{\rm Z}=-(1+q)\mathcal{A}_q(qc).}
\]
Proposition~\ref{airy} thus reads $\F=1-z S_{\rm Z}/R_{\rm Z}$.

\subsection{The two branches for \texorpdfstring{$\Av(4123,4312)$}{Av(4123,4312)}}\label{sec:C}
Zinn-Justin
\cite[Theorem~4.3 and Lemma~4.12]{zinn} obtained a product--sum
representation and continued it to the quadratic surface.
We evaluate the difference of its branches as a product.
In \eqref{two} put
\begin{gather*}
 \CopyFormula{d=\frac{(1+q)(1-3q+q^2)}{q^2},\qquad
 B_C=1+q+qd=\frac{(1+q)(1-q)^2}{q},}\\
 \CopyFormula{n_j=L\big((1-t)s^j\big),\qquad W(x)=\sum_{j\ge0}n_j x^j .}
\end{gather*}
Then $n_0=1$, $n_j=O(q^j)$, and
\begin{equation}\label{GC}
 \CopyFormula{F_C(z)=\frac{1+q}{q}\big(1+(q-1)W(q)\big).}
\end{equation}
Indeed $1/(1-t)=(1+q)(1-s)/(1-qs)$.

\begin{lemma}[Moment form of Zinn-Justin's equation {\cite[Proposition~4.1]{zinn}}]\label{inhom}
For every $j\ge1$,
\begin{equation}\label{recC}
 \CopyFormula{(1-Q^j)(q n_{j-1}+n_{j+1})+(qd+(1+q)Q^j)n_j=B_C Q^j.}
\end{equation}
\end{lemma}
\begin{proof}
Set $g(t)=p(t)G(t)$ in \eqref{two}. Using
$p(k)/p(t)=z^2/(1-z-t)^2$ gives
\[
 \CopyFormula{L\big((p^2-z^2t^2)G(t)\big)
 =-L\left(\frac{z^4tk}{(1-z-t)^2}G(k)\right).}
\]
Here $p+zt=(1-t)(t-z)$ and
$p(T(s))-zT(s)=-zvq(1+ds+s^2/q)/(1-s)^2$.
With $G(T(s))=(1-s)^3 H(s)$, cancellation of scalar factors gives
\[
 \CopyFormula{M\big((1-s/Q)(1+ds+s^2/q) H(s)\big)
 =Q M\big((1-s/q)(1-s)^2H(Qs)\big),
 \qquad M(f)=L((1-t)f(s)).}
\]
For $i\ge0$ let
\[
 \CopyFormula{E_i=M\big((1+ds+s^2/q)s^i
       -Q(1-s/q)(1-s)(Qs)^i\big).}
\]
For $i=-1$ the expression inside $M$ is regular after cancellation,
and $E_{-1}=B_C/q$. Taking $H=s^i$ gives $E_i-E_{i+1}/Q=0$.
This also holds for $i=-1$, since the actual test function
$g=p(1-s)^3/s$ is regular and the two apparent polar terms cancel
before $L$ is applied. Thus $qE_{j-1}=B_C Q^j$ as claimed.
Dividing out $1-s/Q$ as a test function would lose this boundary term.
\end{proof}
Multiplication by $x^{j+1}$ and summation give
\begin{equation}\label{dilation}
 \CopyFormula{(1-rx)(1-r'x)W(x)
  =Q^{-1}(1-Qx)(1-qQx)W(Qx)+1-Q^{-1}+\frac{B_C x}{1-Qx},}
\end{equation}
where $r,r'$ denote the two roots of $X^2+qdX+q=0$.
The prime on $r'$ labels the other root. To recover Zinn-Justin's
equation from Lemma~\ref{inhom}, make the change of series
\[
 \CopyFormula{W(x)=\frac{1-\kappa x\Psi(x)}{1-qx},\qquad
 \kappa=\frac{q(1-q)}{1+q}.}
\]
Here $W(0)=1$ makes $\Psi$ regular in $x$. Substitution in
\eqref{dilation} and cancellation of the common factor give
\[
 \CopyFormula{(1+qd x+qx^2)\Psi(x)
  =(1-qx)(1-Qx)\Psi(Qx)+\frac{(1-Q)^2x}{q(1-Qx)} .}
\]
This is exactly \cite[eq.~(4.2)]{zinn}. Conversely, expanding
\eqref{dilation} in $x$ recovers \eqref{recC}.
Equation~\eqref{GC} becomes $\G(z)=1+\kappa\Psi(q)$, in agreement
with \cite[eq.~(4.12)]{zinn}.

In the notation of \cite[eqs.~(4.23), (4.31)]{zinn}, our small root
is $-v(q)$, where $v$ in that reference satisfies
$qv^2-(1+q)(1-3q+q^2)v+q^2=0$. Thus it equals $q$ times the root
called $r$ there. Our small branch is
$r=-q^2+O(q^3)$ at zero, with $r'=q/r$. The solution of the
homogeneous version of \eqref{recC} with initial data $0,1$ has
generating function
\begin{equation}\label{U}
 \CopyFormula{U(x)=\sum_{j\ge0}U_jx^j
   =x\frac{(Qx;q)_\infty}{(rx,r'x;Q)_\infty},}
\end{equation}
by substitution in the homogeneous version of \eqref{dilation}.

Define, for $t=r$ or $r'$,
\[
 \CopyFormula{y_j(t)=t^j\sum_{k\ge0}
 \frac{(t,t/q;Q)_k}{(Q,t^2q;Q)_k}Q^{(j+1)k},\qquad
 H(t)=y_0(t)=\frac{(tq;q)_\infty}{(t^2q,Q;Q)_\infty}.}
\]
The evaluation at index $j=0$ uses the $q$-Gauss sum
\cite{gr} (see also \cite[Eq.~17.6.1]{dlmf}) with
$(a,b,c)=(t,t/q,t^2q)$, so $c/(ab)=Q$. In general one has
\begin{equation}\label{gauss}
 \CopyFormula{\sum_{k\ge0}\frac{(a,b;Q)_k}{(Q,c;Q)_k}
             \left(\frac{c}{ab}\right)^k
 =\frac{(c/a,c/b;Q)_\infty}{(c,c/(ab);Q)_\infty},
 \qquad |c/(ab)|<1 .}
\end{equation}
Each $y_j(t)$ solves the homogeneous recurrence. In fact the
coefficient ratio for the expansion $t^j\sum a_kQ^{jk}$ is
\[
 \CopyFormula{a_k/a_{k-1}=Q
 \frac{(1-tQ^{k-1})(1-(t/q)Q^{k-1})}
      {(1-Q^k)(1-t^2q Q^{k-1})}}
\]
by the quadratic equation for $t$. These formulas are used first
away from zeros of the denominators and then meromorphically.
In particular the ratio is read after cross multiplication if a
numerator vanishes.

\begin{prop}[Branch difference on Zinn-Justin's surface {\cite[Lemma~4.12]{zinn}}]\label{branches}
On an open set past the first positive discriminant point, the two
analytic continuations $F_{C,r},F_{C,r'}$ of $\CopyFormula{F_C}$ in the $q$-coordinate
satisfy
\begin{equation}\label{difference}
 \CopyFormula{F_{C,r}-F_{C,r'}
  =\frac{q^2-1}{q}\,
    \frac{r-r'}{H(r)H(r')}\, B_C\, U(1/q)U(q).}
\end{equation}
The right side continues meromorphically on the two-sheeted
algebraic curve over $0<|q|<1$.
\end{prop}
\begin{proof}
For the small branch put $f_j=y_j(r)/H(r)$ and
$w_j=f_jn_{j+1}-f_{j+1}n_j$. By \eqref{recC},
\[
 \CopyFormula{w_j=q w_{j-1}+\frac{B_C Q^j f_j}{1-Q^j}.}
\]
Since $f_j=O(q^{2j})$ and $n_j=O(q^j)$ as formal series,
$q^{-j}w_j\to0$ coefficientwise. Thus
\begin{equation}\label{n1}
 \CopyFormula{n_1(r)=f_1-B_C\sum_{j\ge1}\frac{q^j f_j}{1-Q^j}.}
\end{equation}
This expression is analytic near $q=0$ after removal of the
apparent singularity there. It continues along the small branch
to the first positive discriminant point and around that point.
Indeed for $0<q<1$ the quantity $qd/\sqrt q$ equals
$\ell(\ell^2-5)$ with $\ell=\sqrt q+1/\sqrt q$.
It decreases strictly from infinity to $-2$, with nonzero derivative
where its value is $2$. At that simple branch point $r=r'=-\sqrt q$.
The small root up to that point has modulus $\le\sqrt q$ and immediately
beyond it both roots have modulus $\sqrt q$. Thus the displayed
series converge normally locally along the indicated paths, with
$H$ finite and nonzero. A circuit interchanges the roots.

To identify the germ in \eqref{GC}, prepend a single minimum
step inserting $I_m$ to any length-$n$ return from $I_m$.
The resulting permutations of length $n+1$ give an exponential
bound by \cite{mt}, so $|x_m|\le C(C'|z|)^m$ near zero.
Cauchy's coefficient estimate on $|t|=C''|q|$ for large $C''$
then gives $|n_j|\le C(C_1|q|)^j$ by applying $L$ to
$(1-t)s^j$, since $|s|=O(|q|)$ there. Thus $W(q)$ converges at
the start. On compact parts of the continuation path away from
zero, \eqref{recC} has uniformly bounded multipliers, giving a
common positive radius of convergence in $x$ for $W(x)$.
Finitely many applications of \eqref{dilation} then continue
$W$ meromorphically to $x=q$ locally.

Work just beyond the branch point on the real interval where
$|r|=|r'|=\sqrt q$. The determinant
$y_{j+1}(r)y_j(r')-y_j(r)y_{j+1}(r')$ is $q^j$ times its value at
$j=0$. Dividing by $q^j$ and taking $j\to\infty$ gives $r-r'$,
since $y_j(t)/t^j=1+O(Q^j)$. Thus the two normalized homogeneous
solutions differ by $(r-r')U_j/(H(r)H(r'))$. Subtracting
\eqref{n1} on the two branches gives the same factor times
\[
 \CopyFormula{1-B_C\sum_{j\ge1}\frac{q^j U_j}{1-Q^j}
    =1-B_C\sum_{k\ge1}U(Q^k/q).}
\]
Here the radius of convergence in \eqref{U} is at least $1/\sqrt q$ and
$Q^k/q\le q<1/\sqrt q$ for $k\ge1$. Thus
$\sum_{j\ge1}|U_j|q^j/(1-Q^j)<\infty$, justifying the interchange. The missing
$k=0$ term can be included by the product expression, even though
the Taylor series for $U$ need not converge at $1/q$. In fact
\begin{align*}
 \CopyFormula{\sum_{k\ge0}U(Q^k/q)}&\CopyFormula{=U(1/q)\sum_{k\ge0}\frac{(r/q,r'/q;Q)_k}{(q,Q;Q)_k}Q^k}\\
 &\CopyFormula{=U(1/q)\frac{(qr',qr;Q)_\infty}{(q,Q;Q)_\infty}
    =\frac{1}{q(1-r/q)(1-r'/q)}=\frac{1}{B_C}}
\end{align*}
by \eqref{gauss} with $(a,b,c)=(r/q,r'/q,q)$. The bracket therefore equals $B_C U(1/q)$.
Finally the difference of the two full solutions has initial value
zero, so its generating series is the difference of their first
moments times $U(x)$. Equation \eqref{GC} gives \eqref{difference}.
Normal convergence of the infinite products proves the last assertion.
\end{proof}

\section{Directional sums for the two pairs}\label{sec:jumps}
Both proofs start from an asymptotic expansion which can be
differentiated on smaller sectors. A differential equation for the
function then holds formally for the expansion, by uniqueness of
asymptotic coefficients. We compare sums of that formal series, without having
to identify any particular sum with the original function.

We recall two elementary facts. In characteristic zero, being DA
is equivalent to finite transcendence degree of the field generated
by all derivatives over the base. Indeed, in a relation of least
order and then least degree in the last derivative, the partial
derivative in that variable cannot vanish on the solution.
Differentiating therefore gives the next derivative rationally, and
induction gives the rest. The converse is algebraic dependence.
Thus DA elements form a field closed under taking antiderivatives.
Under a nonconstant analytic substitution $z=z(h)$,
$d/dz=(z'(h))^{-1}d/dh$ induces an invertible triangular change
of derivatives over the new meromorphic field, even if $z'(0)=0$. Differential identities persist along
analytic continuation after clearing denominators.

\subsection{What a differential equation implies for the jumps}\label{sec:criterion}

We use $\C[[h]]$ for formal power series and $\C\{h\}$ for
convergent power series at zero, with analogous notation in several
variables. An analytic unit has nonzero constant term. Let
$\K=\C\{h\}[h^{-1}]$ be the field of meromorphic germs at zero
and set $\delta=h^2d/dh$. For a formal series $\hY=\sum c_n h^n$,
a \emph{directional sum} means its ordinary Borel--Laplace sum.
More precisely, the Borel germ $\sum_{n\ge1}c_n\xi^{n-1}/(n-1)!$
must converge at zero and extend to a wedge about the integration
ray with at most exponential growth. Integrating this continuation
against $\e^{-\xi/h}\,d\xi$ along the ray and adding $c_0$ gives
the sum. Here a wedge about a ray includes a disc about the origin
and a sector of positive opening containing that ray. A sector of
summation in $h$ is taken near zero inside
$|\arg h-\theta|<\pi/2$ for an integration ray of angle $\theta$.
We call the difference of two such sums on their overlap a jump.

\begin{theorem}[An order bound from exponential rates]\label{obstruction}
Let $\hY\in\C[[h]]$. Suppose that for each $\Omega$ in a set
$\Lambda\subset\C\setminus\{0\}$ two directional sums of $\CopyFormula{\widehat{Y}}$
exist on a common sector containing the ray $\arg h=\arg\Omega$.
Assume their difference there is
\[
 \CopyFormula{J_\Omega(h)=X A_\Omega(h,X),\qquad X=\mathrm{e}^{-\Omega/h},
 \qquad A_\Omega\in\mathbb{C}\{h,X\},\quad A_\Omega(0,0)\ne0.}
\]
If $\CopyFormula{\widehat{Y}}$ satisfies a nonzero algebraic differential equation of
order at most $m$ over $\K$, then $|\Lambda|\le m$. In particular,
infinitely many distinct rates imply differential transcendence.
\end{theorem}

The multisummability theorems of Braaksma \cite{braaksma} and
Ramis and Sibuya \cite{rs} construct sums for formal solutions of
nonlinear meromorphic systems under their respective hypotheses.
For nonresonant rank-one systems, Costin \cite{rank} describes
the change of transseries across Stokes lines.
Here ordinary $1$-sums will be available directly. The issue is
how many distinct leading rates are possible for an implicit
scalar equation, even if different rates are detected on different
sectors. The order bound is sharp.

We first recall how summation acts on differential relations
\cite[Corollary~7.8 and the paragraph following Definition~9.6]{sauzin}. For series with zero constant term,
multiplication becomes convolution of their Borel transforms, by
the beta integral on monomials. Convolution preserves exponential
growth on a common wedge and the Laplace integral takes it to
multiplication by Fubini's theorem. Constants are handled separately.
The operator $\delta$ becomes multiplication by $\xi$, as is also
seen by differentiating the integral. Convergent series sum to
themselves. Thus after replacing $d/dh$ by $h^{-2}\delta$ and
clearing poles, every formal differential relation holds for each
directional sum. Taylor expansion on a short initial segment and
exponential decay on the rest of the ray give the stated series
as an asymptotic expansion on closed subsectors, differentiable on
smaller sectors by Cauchy's formula.

For later use, write $P[u]=P(x,u,\partial u,\ldots,\partial^m u)$
for a derivation $\partial$ and put
$\|v\|_m=\max_{0\le j\le m}\|\partial^jv\|_\infty$ on the set in
question. For bounded coefficients and bounded $\|u\|_m$, Taylor
expansion of the polynomial gives, uniformly as
$\|v\|_m+\|e\|_m\to0$,
\begin{equation}\label{estimate}
 \CopyFormula{P[u+v+e]=P[u]+\sum_{j=0}^m P_{Y_j}[u]\,\partial^jv
               +O(\|v\|_m^2+\|e\|_m).}
\end{equation}
On a ray we take $e=0$. In Section~\ref{sec:res} we will allow
a small truncation error $e$ on a circle.

\begin{proof}[Proof of Theorem~\ref{obstruction}]
Suppose there is a relation of order at most $m$. Choose one of
least total degree in $\hY,\delta\hY,\ldots,\delta^m\hY$ and clear
coefficient poles. Every nonzero partial $P_{Y_j}$ remains nonzero
on this formal jet by minimality, and at least one exists. Writing
$\ord_h$ for the least exponent and $\ord_h 0=+\infty$, put
\[
 \CopyFormula{\nu=\min_j\operatorname{ord}_h P_{Y_j}[\widehat{Y}],\qquad
 Q(Z)=\sum_{j=0}^m [h^\nu]P_{Y_j}[\widehat{Y}]\,Z^j .}
\]
This nonzero polynomial of degree at most $m$ is independent of
the direction.

Fix $\Omega\in\Lambda$ and write $J=J_\Omega$. On the central
ray $J$ is eventually nonzero and smaller in modulus than every
power of $|h|$. On functions of $(h,X)$ the operator $\delta$ acts
as $h^2\partial_h+\Omega X\partial_X$. Thus $\delta^jJ/J\to\Omega^j$
for every fixed $j$, by evaluating the analytic factors left after
division by $X$ at $(0,0)$. Both sums $u$ and $u+J$ satisfy $P=0$.
Equation~\eqref{estimate} gives
\[
 \CopyFormula{0=\sum_{j=0}^m P_{Y_j}[u]\delta^jJ+O(|J|^2).}
\]
Divide by $h^\nu J$ and use the common expansion. The error tends
to zero, so $Q(\Omega)=0$. Counting roots proves the assertion.
\end{proof}

To see sharpness, for $m\ge1$ choose $m$ nonzero complex numbers
$\Omega_1,\ldots,\Omega_m$ on distinct rays. Let $\CopyFormula{\widehat{Y}}$ have constant
term zero and Borel transform
\[
 \CopyFormula{b(\xi)=\sum_{j=1}^m\frac{1}{\xi-\Omega_j}.}
\]
On either side of each pole direction take two nearby rays enclosing
just that pole. Their Laplace sums differ, in the order lower minus
upper, by $2\pi\ii\e^{-\Omega_j/h}$ by the residue theorem.
Theorem~\ref{obstruction} gives a lower bound of $m$. Conversely,
$\prod_{j=1}^m(\delta-\Omega_j)\hY$ has polynomial Borel transform
$\prod_{j=1}^m(\xi-\Omega_j)b(\xi)$, hence is a polynomial in $h$.
This gives an inhomogeneous linear equation of order $m$.

\subsection{Euler--Maclaurin remainders with a moving parameter}
The two expansions we need differ by a power of $h$. We treat
them together, adapting the Euler--Maclaurin Borel transform of
Costin and Garoufalidis \cite[Theorem~2]{costin} to a half-line
with a parameter. In the logarithmic case, Garoufalidis and
Kashaev \cite[Theorem~1.1 and the discussion of Eq.~(22)]{gk}
computed the Borel transform and logarithmic jumps for Faddeev's
quantum dilogarithm. For $q$-Pochhammer symbols, Fantini and Rella
\cite[Propositions~3.1, 3.4 and Corollaries~3.3, 3.6]{fr} obtained
pole and jump formulas, and Aljanabi and Mondal
\cite[Propositions~3.1--3.3]{am} treated parameters of the form
$\e^{-2\pi\ii r_1}p^{r_2}$ with real $r_1,r_2$. In our application
the arguments are analytic germs whose limiting moduli differ from
one. We track the motion of the poles to isolate each leading rate.

Let $g(t,h)$ be holomorphic for $|h|$ small and $t$ near zero
and in a sector about a ray, with $g$ and each fixed $t$-derivative
exponentially decreasing at infinity uniformly on a smaller closed
sector. Let $I_g(h)$ be the integral of $g(t,h)\,dt$ from zero to
infinity along that ray. It is holomorphic in $h$ and the ray can be
rotated within the sector. For $\epsilon=0,1$ and $\arg h$ in
this smaller sector, Euler--Maclaurin summation
\cite[Eq.~2.10.1]{dlmf} gives
\begin{align}
 \CopyFormula{h^{1-\epsilon}\sum_{j\ge0}g(jh,h)}&\CopyFormula{\sim h^{-\epsilon} I_g(h)+\tfrac12 h^{1-\epsilon}g(0,h)
      +\widehat{Y}_\epsilon[g],}\label{em}\\
 \CopyFormula{\widehat{Y}_\epsilon[g]}&\CopyFormula{=-\sum_{m\ge1}\frac{B_{2m}}{(2m)!}\,
    h^{2m-\epsilon}\partial_t^{2m-1}g(0,h).}\label{tail}
\end{align}
Here $s/(\e^s-1)=\sum_{j\ge0}B_j s^j/j!$ defines the Bernoulli numbers. Expand all germs at zero.
Indeed the remainder through index $M$ is bounded by a constant
times $|h|^{2M-\epsilon}$, by integrating the absolute value of
$\partial_t^{2M}g$ on the ray of $h$. Taking one extra term gives
the asserted expansion. Cauchy's formula permits differentiation
on narrower sectors.

Put $c_k=\ii/(2\pi k)$, $G=\partial_t^\epsilon g$, and set
\begin{equation}\label{kernel}
 \CopyFormula{K_\epsilon(\xi,h)=\sum_{k\ge1}c_k^{1+\epsilon}
  \big(G(c_k\xi,h)-(-1)^\epsilon G(-c_k\xi,h)\big).}
\end{equation}
The series converges normally near $(0,0)$. The formal rule
$\xi^n\mapsto n!h^{n+1}$, keeping the coefficient germs, takes
$K_\epsilon$ to \eqref{tail}. For $\epsilon=0$ this follows by
Taylor expansion and
$2\sum_{k\ge1}c_k^{2m}=-B_{2m}/(2m)!$.
For $\epsilon=1$ use $K_1=\partial_\xi K_0$ and $K_0(0,h)=0$.

We explain why a parameter-dependent kernel $K$ gives an ordinary
directional sum. Suppose it is holomorphic on a wedge for $|h|<r$
and bounded there by $C\e^{C|\xi|}$. Write $K=\sum_{j\ge0}b_j(\xi)h^j$
and $\I b(\xi)=\int_0^\xi b(s)\,ds$. The ordinary Borel transform
of the series obtained by the formal rule is $\sum_{j\ge0}\I^j b_j$,
since multiplication by $h$ corresponds to integration from zero. Cauchy's estimate
in $h$ and integration on the segment give
\[
 \CopyFormula{|\mathcal{I}^j b_j(\xi)|\le C\mathrm{e}^{C|\xi|}(2|\xi|/r)^j/j!.}
\]
Thus the transform has exponential growth. Each primitive multiplies
the Laplace integral by $h$ by integration by parts. Termwise
integration recovers $\int_0^{\e^{\ii\theta}\infty}
\e^{-\xi/h}K(\xi,h)\,d\xi$ for the chosen direction $\theta$.

In both applications $G$ is meromorphic in $t$. Choose two nearby
rays in the open fourth quadrant. Suppose the closed sector between
them, rotated by $\pi/2$, contains just one pole $\lambda(h)$
of $G$, simple and strictly inside, and the opposite sector contains
none. Assume this holds for all small $|h|$, with analytic pole and
residue $a(h)$, $a(0)\ne0$. In the two rotated sectors suppose
$G$ has at most uniform exponential growth at infinity. Write
\[
 \CopyFormula{\omega(h)=-2\pi\mathrm{i}\lambda(h),\qquad
 \Omega=\omega(0),\qquad Z=\mathrm{e}^{-\omega(h)/h}.}
\]
Choose the bounding rays with a small angular margin free of poles.
On their wedges the terms $k>C_0|\xi|$ of \eqref{kernel}, with
$C_0$ large, are $O((1+|\xi|)/k^2)$ by the local Taylor expansion.
The remaining terms are bounded by $C\e^{C|\xi|}/k$, uniformly in
a smaller $h$-disc. These absolute bounds justify summation under
the integral and give the required exponential growth.

Rotate the contour for each $k$ separately, for $h$ in a small
sector about $\arg\Omega$. On the arc of radius $R$,
$\Re(\xi/h)\ge cR/|h|$ for some $c>0$, so its integral tends
to zero for sufficiently small $|h|$. The only pole crossed is
$k\omega(h)$, with residue $c_k^\epsilon a(h)$ in the kernel.
The lower sum minus the upper sum is therefore
\begin{equation}\label{jump}
 \CopyFormula{2\pi\mathrm{i} a(h)\sum_{k\ge1} c_k^\epsilon Z^k
  =\begin{cases}
    2\pi\mathrm{i} a(h) Z/(1-Z), &\epsilon=0,\\
    a(h)\log(1-Z), &\epsilon=1 .
   \end{cases}}
\end{equation}
Here $|Z|<1$ and the logarithm vanishes at $Z=0$.
Since $(\omega(h)-\Omega)/h$ is holomorphic,
$Z/\e^{-\Omega/h}$ is an analytic unit. Both jumps have
the form required by Theorem~\ref{obstruction}.

\subsection{The Lambert series at its fixed-point collision}\label{sec:borel}
Return to $F=F_A$ and the parameters of \eqref{parameters}.
The discriminant of the fixed points is
\[
 \CopyFormula{\Delta=(1-a^2)^2-4z=d(1-3a-a^2-a^3).}
\]
Let $a_*$ be the unique root in $(0,1/3)$ of the cubic factor,
and set $\zs=a_*(1-a_*)$. The zero of $\Delta$ at $\zs$ is simple.
For $0<z<\zs$ the roots are positive, with sum less than one.
Since $d-v=u(1-v)>0$, we have $0<u<v<d$ and therefore
\[
 \CopyFormula{0<q,w<1,\qquad R>1.}
\]
On a neighborhood of every compact subinterval of $[0,\zs)$, the
tail of $S$ converges normally since $|q|,|w|$ are uniformly less
than one. Only finitely many initial summands can have poles.
Equation \eqref{formula} thus defines an analytic germ at zero and a
meromorphic continuation along the interval. In particular a
differential identity valid at zero continues past intermediate poles
as an identity of meromorphic functions.

Write $\tau=v-u=\sqrt{\Delta}$ and use a subscript $*$ for evaluation
at the collision. The local inverse theorem makes $z$ an analytic
function of $\tau^2$ near zero. With logarithms real on the positive
branch,
\[
 \CopyFormula{h=-\log q=\log\frac{d-u}{d-v}
     =\frac{\tau}{d_*-u_*}+O(\tau^2),\qquad
 -\log w=\frac{\tau}{u_*}+O(\tau^2).}
\]
Hence $h$ is a local coordinate on the two-sheeted surface. The
functions $z=z(h)$, $L(h)=\log R$ and $\beta(h)=-(\log w)/h$
are convergent germs with
\[
 \CopyFormula{L_0=L(0)=\log(2/d_*)>0,\qquad \beta(0)=(d_*-u_*)/u_*>0 .}
\]
Put
\begin{equation}\label{Y}
 \CopyFormula{Y(h)=\frac{hS}{w}=h\sum_{j\ge0} f(jh,h),\qquad
 f(t,h)=\frac{\exp(-\beta(h)t)}{1-\exp(L(h)-t)}.}
\end{equation}
This is meromorphic on a small punctured sector about the positive
axis. On compact subsets the tail converges normally because
$\Re h>0$ and $\Re(\beta(h)h)>0$.

If $F_A$ were DA, so would be $Y$ over $\K$, since \eqref{formula}
is invertible over this field and $z(h)$ is nonconstant. Take
$0<\alpha_1<\arg h<\alpha_2<\arctan(2\pi/L_0)$, with $\alpha_2$
small. The poles of $f$ in $t$ are $L(h)+2\pi\ii\ell$ for
$\ell\in\mathbb Z$. Thus a slightly enlarged closed sector in $t$
with these angles avoids them uniformly for small $|h|$. All fixed
$t$-derivatives decrease exponentially there since $\beta(0)>0$.
By \eqref{em} with $\epsilon=0$, the formal tail $\hY_0[f]$ would
be DA over $\K$ after subtraction of the convergent terms.

For each $\ell\ge1$ isolate the pole $\lambda(h)=L(h)+2\pi\ii\ell$
by a narrow sector in the first quadrant. At $h=0$ its direction
is isolated, and the opposite sector has no pole. Both conditions
persist for small $|h|$, since the only limiting directions of
the poles at infinity are vertical. In either sector $|\Re t|$
grows at least linearly in $|t|$, so the explicit denominator
in \eqref{Y} gives the required exponential bound at infinity.
The residue is $\exp(-\beta(h)\lambda(h))$. Formula~\eqref{jump}
now gives the distinct rates
\[
 \CopyFormula{\Omega_\ell=4\pi^2\ell-2\pi\mathrm{i} L_0\qquad(\ell\ge1).}
\]
This contradicts Theorem~\ref{obstruction} and proves the claim
for $A$.

\subsection{The branch difference at a fourth root of unity}
Suppose $F_C$ were DA. Its two continuations in
Proposition~\ref{branches} would satisfy the continued equation,
so their difference would be DA. We can continue the product
\eqref{difference} towards $\ii$ inside $0<|q|<1$ on the quadratic
surface, avoiding isolated exceptional points. Changing sheets
only changes the sign. Put $q=\ii\e^{-h/4}$ and $p=q^4=\e^{-h}$.
At $h=0$ we have $r+r'=3(1+\ii)$ and $rr'=\ii$, so the roots
are regular and can be labeled by
\[
 \CopyFormula{r(0)=R\mathrm{e}^{\pi\mathrm{i}/4},\qquad r'(0)=R^{-1}\mathrm{e}^{\pi\mathrm{i}/4},
 \qquad R=\frac{3\sqrt2+\sqrt{14}}2>1 .}
\]
Set $P_0=(qr,qr';Q)_\infty$. From \eqref{U} we get
\[
 \CopyFormula{U(q)=\frac{q(q;q)_\infty}{(1-q)(1-q^2)P_0},\qquad
 U(1/q)=\frac{(q;q)_\infty}{B_C P_0},}
\]
since $B_C=q(1-r/q)(1-r'/q)$. Substitution gives the exact identity
\begin{equation}\label{split}
 \CopyFormula{F_{C,r}-F_{C,r'}=-\frac{r-r'}{1-q}\,\frac{B(h)}{P_0^2},\qquad
 B(h)=(q;q)_\infty^2(Q;Q)_\infty^2
      \frac{(r^2q,r'^2q;Q)_\infty}{(rq,r'q;q)_\infty}.}
\end{equation}

The factors of $B$ pair up. Write $\theta_a(x)=(x,a/x;a)_\infty$.
Since $rr'=q$, the quotient of products on the right is
\[
 \CopyFormula{\frac{\theta_Q(r^2q)}{\theta_q(rq)}
          \frac{(1-1/r)(1-q/r)}{1-q/r^2}.}
\]
Grouping factors by residue classes gives
$\theta_a(x)=\prod_{j=0}^{k-1}\theta_p(xa^j)$ if $a^k=p$, and
\[
 \CopyFormula{(q;q)_\infty^2(Q;Q)_\infty^2
   =(p;p)_\infty^4\theta_p(q)^2\theta_p(Q)^2.}
\]
All resulting arguments $x(h)$ of $\theta_p$ have $x(0)\ne0,1$.
On a sector of sufficiently small strictly positive angles,
the logarithm of $B$ has a differentiable asymptotic expansion
of the form $b(h)+c\log h$ with $b\in\K$, $c\in\C$.
Indeed, the eta transformation \cite[Eq.~23.18.5]{dlmf} gives
\[
 \CopyFormula{\log(p;p)_\infty=-\frac{\pi^2}{6h}
       +\frac12\log(2\pi/h)+\frac h{24}+O(\mathrm{e}^{-c_1/|h|})}
\]
for some $c_1>0$. For $\theta_p(x)$, use the identity
$\theta_p(x)=(x,x^{-1};p)_\infty/(1-x^{-1})$ and apply
\eqref{em} with $\epsilon=1$ to
\[
 \CopyFormula{g(t,h)=\log(1-x\mathrm{e}^{-t})+\log(1-x^{-1}\mathrm{e}^{-t}).}
\]
Choose the logarithms tending to zero at infinity. A common narrow
tilted $t$-sector avoids all zeros uniformly for small $|h|$.
Indeed the finitely many families of zeros at $h=0$ are vertical
arithmetic progressions missing zero, and a small positive tilt
also avoids any positive real zeros. The same choice works for
the factors of $P_0$ below. Near $t=0$ the identity
$\exp(g+t)=2\cosh t-x-x^{-1}$ makes $g+t$ even. Thus the
only nonzero odd derivative of $g$ at zero is $g_t(0,h)=-1$.
The tail in \eqref{tail} reduces to $h/12$. This proves the
assertion about $\log B$ at the level of expansions.

It remains to examine the unpaired factors
\[
 \CopyFormula{P_0=\prod_{w\in\mathcal W}(w;p)_\infty,\qquad
 \mathcal W=\{qr,qr',q^3r,q^3r'\}.}
\]
For $g(t,h)=\sum_{w\in\mathcal W}\log(1-w\e^{-t})$,
formula~\eqref{em} with $\epsilon=1$ gives the expansion of
$\log P_0$. To dispense with logarithmic constants, take the
logarithmic derivative of \eqref{split} on the tilted sector.
The left side would have DA logarithmic derivative over $\K$.
On the right, the prefactor and $B$ contribute a formal Laurent
expansion in $\K$, as do the two initial terms of \eqref{em}
after differentiation. The remaining term is
$-2(d/dh)\hY_1[g]$. Hence $\hY_1[g]$ would be DA over $\K$ by
formal comparison and closure under antiderivatives.

Now $G=g_t=\sum_w w\e^{-t}/(1-w\e^{-t})$ has simple poles of
residue one. Their positions at $h=0$ are
\[
 \CopyFormula{\pm\log R+\mathrm{i}\beta,\qquad
 \beta\in\{3\pi/4,-\pi/4\}+2\pi\mathbb Z .}
\]
Choose the poles of the factor $qr$ with
$\lambda(0)=\log R+\ii(3\pi/4+2\pi\ell)$, $\ell\ge0$.
Each direction is isolated. A pole on the opposite ray would
have to be exactly $-\lambda(0)$ by the real parts, which the
two imaginary congruence classes exclude. As in the Lambert case
these angular separations persist for each fixed $\ell$ and small
$|h|$. The function $G$ is bounded at infinity on both rotated
sectors because $|\Re t|$ grows linearly there. Consequently
\eqref{jump} yields one logarithmic jump for each of the rates
\[
 \CopyFormula{\Omega_\ell=2\pi(3\pi/4+2\pi\ell)-2\pi\mathrm{i}\log R\qquad(\ell\ge0).}
\]
Theorem~\ref{obstruction} gives the desired contradiction for $C$.

\section{Ramanujan quotients and residues at roots of unity}\label{sec:D}
Ogawara \cite{ogawara} proved differential transcendence for
nontrivial solutions of the Ramanujan difference equation with fixed
base $q$, using differentiation in the argument. In the next result
we differentiate with respect to the base $q$ itself and allow the
argument to vary with it. Along this curve the total derivative involves both the base and
the argument. Write $\mathcal M_1=\C\{q-1\}[(q-1)^{-1}]$.

\begin{theorem}[Ramanujan quotients with a moving argument]\label{ram}
Let $x\in\mathcal M_1$ have a pole of integer order $d\ge2$ at
$q=1$, and let $\sigma\in\C\setminus\{0\}$ be constant.
Use $q^\sigma=\exp(\sigma\log q)$ with $\log 1=0$. On the part
of a sufficiently small neighborhood of $1$ in $|q|<1$, the
meromorphic function
\[
 \CopyFormula{\mathcal R_{\sigma,x}(q)=\frac{\mathcal{A}_q(q^\sigma x(q))}{\mathcal{A}_q(x(q))}}
\]
is differentially transcendental over $\mathcal M_1$ for $d/dq$,
and hence over $\C(q)$.
\end{theorem}

The case $D$ has $x(q)=q/((1+q)(1-q)^2)$ and $\sigma=1$.
For $\sigma=0$ the quotient is identically one.

For the argument $c$ in Proposition~\ref{airy}, Zinn-Justin \cite[Lemma~3.8 and
Theorem~3.9]{zinn} used Poisson summation for a real approach to
$q=1$, where competing frequencies give oscillatory asymptotics.
We choose a complex path depending on the leading coefficient
of $x$ to isolate one Gaussian for both arguments and obtain
a formal quotient at $q=1$. A differential equation for this series would force
its finite truncations to satisfy an estimate of arbitrarily fast
decay. At a primitive root of unity a simple pole gives a lower bound
that contradicts this estimate. The leading term of the normalized residue vanishes for
$\sigma\in2\mathbb Z$, so we treat these shifts by a recurrence.

\subsection{Reduction to a formal quotient}\label{sec:gaussian}
Reset the local variables for this section. In particular $d$ is
the pole order from Theorem~\ref{ram}. Write $h=-\log q=t^2$ and
$x(\e^{-h})=h^{-d}u(h)$ with $u$ holomorphic
and $u(0)\ne0$. Choose a logarithm of $u$ with
$B_{\rm arg}=\Im\log u(0)\in(-\pi,\pi]$. In a small sector about the positive
real axis take $\log h=2\log t$ real on the axis and put
$\mathcal L_x=\log u(h)-d\log h$. Define
\begin{align*}
 \CopyFormula{\phi(y)}&\CopyFormula{=\frac{\sinh(y/2)}{y/2},\quad \phi(0)=1,\qquad
 a(t)=\frac{\mathrm{i}\mathrm{e}^{-(\mathcal L_x+h)/2}}{1-\mathrm{e}^{-h}},}\\
 \CopyFormula{b(t)}&\CopyFormula{=a(t)\mathrm{e}^{-h/4}\phi(h)
   =\mathrm{i} t^{d-2}\mathrm{e}^{-t^2/4}\exp\big(-\tfrac12\log u(t^2)\big).}
\end{align*}
Both $a$ and $b$ are holomorphic at $t=0$ of order exactly $d-2$.
Write $a_0=a(0)=b(0)$. Using $t$ as the local parameter allows odd $d$. For the argument
$c$ of Proposition~\ref{airy} this gives $a(t)=\ii\sqrt{1+q}$
with the branch positive at $q=1$ for the square root. A simple
pole of $x$ would give $b$ a pole at $t=0$, invalidating the
Taylor estimates below.
For $\tau\in\{0,\sigma\}$ put
\begin{align}
 \CopyFormula{s_k(t)}&\CopyFormula{=\frac{b(t)^k}{k!\prod_{j=1}^k\phi(jt^2)}
   =\frac{a(t)^k(1-q)^k\mathrm{e}^{-hk^2/4}}{(q;q)_k},}\label{sk}\\
 \CopyFormula{f_{\tau,k}(t)}&\CopyFormula{=s_k(t)\mathrm{e}^{\tau kh/2},\qquad
 S_\tau(t)=\sum_{k\ge0}f_{\tau,k}(t),\qquad \mathcal H(t)=S_\sigma(t)/S_0(t).}\label{Sseries}
\end{align}
Hats denote coefficientwise Taylor expansion of the summands followed
by summation and, for $\widehat{\mathcal H}$, formal division.

\Needspace{7\baselineskip}
\begin{lemma}\label{sectors}
In a sufficiently small sector about the positive real $t$-axis,
$S_\tau$ has asymptotic expansion $\widehat S_\tau$, with
$\widehat S_\tau(0)=\exp(a_0)$. On smaller sectors the expansions
can be differentiated any fixed number of times.
\end{lemma}
\begin{proof}
In a closed sector $|\arg y|\le\pi/3$, $\phi$ has no zeros and
its modulus tends uniformly to infinity at infinity. Thus
$|f_{\tau,k}|\le C^{k+1}/k!$ for small $t$ with $|\arg t|\le\pi/6$.
For large $k$ the same bound holds on the full disc $|t|\le2/\sqrt k$,
as $|jt^2|\le4<2\pi$ there for $j\le k$. For the finitely many
remaining indices a fixed small disc suffices. Cauchy's inequalities
give, for each fixed $r$ and all sufficiently large $k$,
\begin{equation}\label{discder}
 \CopyFormula{\sup_{|t|\le3/(2\sqrt k)}|f_{\tau,k}^{(r)}(t)|
       \le C_r^{k+1} k^{r/2}/k!.}
\end{equation}
These bounds give absolute convergence of every Taylor coefficient.
For a fixed expansion through degree $p$, split the sum at
$k=|t|^{-2}$. Below the cutoff the Taylor error for each large $k$
is bounded by $C^{k+1}(\sqrt k\,|t|)^{p+1}/k!$ by Cauchy's estimate.
Above it both the terms and their Taylor polynomials have a total
smaller than any power of $|t|$, by the factorial bound.
This gives the expansion. The constant terms sum to $\exp(a_0)$.
Cauchy's formula on smaller sectors gives the last assertion.
\end{proof}

\begin{lemma}[Complex approach to $q=1$, cf. Zinn-Justin {\cite[Lemma~3.8 and Theorem~3.9]{zinn}}]\label{asympt}
If $\mathcal R_{\sigma,x}$ is DA over $\mathcal M_1$, then
$\widehat{\mathcal H}$ is DA over $\K_t=\C\{t\}[t^{-1}]$ for $d/dt$.
\end{lemma}
\begin{proof}
Let $\Theta(y)=\sum_{n\in\mathbb Z}q^{n^2}(-y)^n$. For $y\ne0$,
Euler's product expansion \cite[Eq.~17.5.1]{dlmf} gives
\begin{equation}\label{airytheta}
 \CopyFormula{(q;q)_\infty\mathcal{A}_q(y)
  =\sum_{k\ge0}\frac{(-1)^k q^{k(k+1)/2}}{(q;q)_k}\Theta(q^k y).}
\end{equation}
Indeed, multiply the bilateral summand by $(q^{n+1};q)_\infty$,
which kills all negative $n$, and expand this product. The double
sum converges absolutely since
$n^2+nk+k(k+1)/2=(n+k/2)^2+k^2/4+k/2$.
For $\Re h>0$, Gaussian Poisson summation gives
\[
 \CopyFormula{\Theta(q^{k+\tau}x)=\sqrt{\pi/h}\sum_{\ell\in\mathbb Z}
 \exp\left(\frac{(\mathcal L_x+(2\ell+1)\pi\mathrm{i}-(k+\tau)h)^2}{4h}\right).}
\]
Here and below $x=x(\e^{-h})$. We choose the branch of $\sqrt h$
positive for $h>0$. The Gaussian transform holds for complex
$\mathcal L_x$ by analytic continuation of the Gaussian integral with
$\Re h>0$. Define
\[
 \CopyFormula{G_\ell=\sqrt{\pi/h}\exp\left(\frac{(\mathcal L_x+(2\ell+1)\pi\mathrm{i})^2}{4h}\right),
 \qquad E_\tau=\exp\left(-\frac{\tau(\mathcal L_x+\pi\mathrm{i})}2+\frac{h\tau^2}4\right).}
\]
Expanding the square in \eqref{airytheta} and using \eqref{sk} gives
\begin{equation}\label{gaussianid}
 \CopyFormula{(q;q)_\infty\mathcal{A}_q(q^\tau x)
  = E_\tau\sum_{\ell\in\mathbb Z}G_\ell\mathrm{e}^{-\pi\mathrm{i}\ell\tau}
     \sum_{k\ge0}(-1)^{k\ell} f_{\tau,k}(t).}
\end{equation}
Indeed $(-1)^k\e^{-(2\ell+1)\pi\ii k/2}=\ii^k(-1)^{k\ell}$ and
\[
 \CopyFormula{q^{k(k+1)/2}\mathrm{e}^{h k^2/4}\mathrm{e}^{-k\mathcal L_x/2}\mathrm{i}^k
   =\mathrm{e}^{-h k^2/4}\big(\mathrm{i}\mathrm{e}^{-(\mathcal L_x+h)/2}\big)^k.}
\]
The factor $\e^{-kh/2}$ from Euler's product is thus included
in $a(t)^k$.
The factorial bound of Lemma~\ref{sectors} and Gaussian decay in
$\ell$ justify the rearrangement in our sector.

Choose the path
\begin{equation}\label{path}
 \CopyFormula{h_\rho=\rho\exp\left(\mathrm{i}\frac{B_{\rm arg}+\pi}{d\log(1/\rho)}\right),
                 \qquad \rho\downarrow0 .}
\end{equation}
Write $\mathcal L_x=A+\ii B$ and $\alpha=\arg h$. Up to a factor independent
of $\ell$, the modulus of $G_\ell$ is
\[
 \CopyFormula{\exp\left(-\frac{\cos\alpha}{4|h|}
     \big((2\ell+1)\pi-(A\tan\alpha-B)\big)^2\right).}
\]
Uniformly on $|h-h_\rho|\le\rho^2$ we have
$A=d\log(1/\rho)+O(1)$, $B=B_{\rm arg}+o(1)$ and
$\alpha=\arg h_\rho+O(\rho)$. Thus $A\tan\alpha-B\to\pi$.
For some $c>0$, $|G_\ell/G_0|\le\exp(-c\ell^2/\rho)$ for $\ell\ne0$.
This absorbs the factor $\exp(\pi|\ell||\Im\tau|)$ in
\eqref{gaussianid}. The leading inner sum $S_0$ tends to
$\e^{a_0}\ne0$, so the denominator is nonzero on these discs for
small $\rho$. In particular the quotient is meromorphic on the
stated domain. For some $\eta>0$ we obtain
\begin{equation}\label{flat}
 \CopyFormula{E_\sigma^{-1}\mathcal R_{\sigma,x}(\mathrm{e}^{-t^2})=\mathcal H(t)+O(\mathrm{e}^{-\eta/\rho}).}
\end{equation}
Discs of radius $\rho^{3/2}/4$ about $\sqrt{h_\rho}$ map inside the
above $h$-discs. By Cauchy's formula the error and every fixed
$t$-derivative of the error are flat along this path.

The substitution $q=\e^{-t^2}$ embeds the coefficient field in
$\K_t$ and changes derivatives by an invertible triangular map.
Although $E_\sigma$ may be multivalued around zero, its logarithmic
$t$-derivative belongs to $\K_t$. Thus $E_\sigma$ is DA there.
Consequently a relation for $\mathcal R_{\sigma,x}$ gives a nonzero
differential polynomial over $\K_t$ annihilating the left-hand side
of \eqref{flat}. After clearing coefficient poles, its asymptotic
expansion on the path vanishes coefficient by coefficient, giving
the asserted formal relation by Lemma~\ref{sectors}.
\end{proof}

\subsection{Truncation estimates and the residue test}\label{sec:res}
Put $S_{\tau,K}=\sum_{k=0}^K f_{\tau,k}$ and $\mathcal H_K=S_{\sigma,K}/S_{0,K}$.
For a polynomial $P(t,Y_0,\ldots,Y_m)$ with holomorphic coefficient
germs at $t=0$, write $P[Y]=P(t,Y,Y',\ldots,Y^{(m)})$, using
$t$-derivatives throughout. The test circles will be
\begin{equation}\label{testcircles}
 \CopyFormula{h_N=\frac{2\pi\mathrm{i}}{N},\qquad t_N=\mathrm{e}^{\pi\mathrm{i}/4}\sqrt{\frac{2\pi}N},
 \qquad \Gamma_N=\{t:|t-t_N|=N^{-4}\}.}
\end{equation}
We first prove the following implication without any restriction on
$\sigma$.

\begin{lemma}[Transfer to a shrinking circle]\label{transfer}
Suppose $P[\widehat{\mathcal H}]=0$. For each fixed $T>0$ one can choose an
integer $L>2$ such that for $K=LN$ and all sufficiently large $N$,
\begin{equation}\label{forced}
 \CopyFormula{\max_{\Gamma_N}|P[\mathcal H_K]|\le\exp(-T N\log N).}
\end{equation}
\end{lemma}
\begin{proof}
By the quotient rule there are an integer $M\ge0$ and a polynomial
$\mathcal P$ in the two lists of derivatives through order $m$,
with holomorphic coefficients, such that
\begin{equation}\label{cleared}
 \CopyFormula{\mathcal E_K=S_{0,K}^{M}P[\mathcal H_K]
      =\mathcal P[S_{\sigma,K},S_{0,K}],\qquad
 \mathcal P[\widehat S_\sigma,\widehat S_0]=0.}
\end{equation}
Let $D_P$ denote the total degree of $\mathcal P$ in these lists.
All constants below may depend on the fixed germs, the shift and
$P$. Constants with a subscript $L$ may also depend on $L$.

\topic{Step 1. An estimate on the inner disc.}
Put $J=\lfloor K\log K/2\rfloor$. On Taylor polynomials modulo
$t^{J+1}$ use the submultiplicative norm
\[
 \CopyFormula{\|f\|_J=\sum_{j=0}^J |[t^j]f|K^{-j/2}.}
\]
For $0\le r\le m$, \eqref{discder} gives, for all large $k$,
\[
 \CopyFormula{|[t^j] f_{\tau,k}^{(r)}|K^{-j/2}
 \le \frac{C^{k+1}k^{m/2}}{k!}
        (2/3)^j(k/K)^{j/2}.}
\]
For $k\le K$ the summed norms are bounded uniformly in $K$.
The finitely many exceptional indices and the coefficient germs
have bounded norms by Cauchy's inequality on a fixed disc.
For $k>K$ we have
$(k/K)^{J/2}\le K^{(k-K)/4}$ by $\log(1+s)\le s$. Hence
\begin{align}
 \CopyFormula{\|\widehat S_\tau^{(r)}-S_{\tau,K}^{(r)}\|_J}&\CopyFormula{\le (J+1)\sum_{k>K}\frac{C^{k+1}k^{m/2}}{k!}(k/K)^{J/2}}\notag\\
 &\CopyFormula{\le\exp(-K\log K+O(K)).}\label{jettail}
\end{align}
Indeed $k!\ge K! K^{k-K}$, leaving a geometric factor
$(C K^{-3/4})^{k-K}$ times a fixed power of $k$.
The formal identity in \eqref{cleared} and submultiplicativity now
give the same bound for $\|\mathcal E_K\|_J$ by differencing
each monomial one factor at a time.

On $|t|\le3/(2\sqrt K)$ all truncated derivatives through order $m$
are uniformly bounded by \eqref{discder}. Thus $\mathcal E_K$ is
holomorphic and uniformly bounded there. Its Taylor tail after
degree $J$ on $|t|\le1/\sqrt K$ is $O((2/3)^J)$. Since
$\tfrac12\log(3/2)>1/6$, we obtain
\begin{equation}\label{inner}
 \CopyFormula{\max_{|t|\le1/\sqrt K}|\mathcal E_K|
     \le \exp(-\gamma K\log K),\qquad \gamma=1/6}
\end{equation}
for large $K$. In particular $\gamma$ does not depend on $L$.

\topic{Step 2. Pole locations and products of distances.}
Fix $L>2$ integral for now. List with multiplicities the points
\begin{equation}\label{polelist}
 \CopyFormula{\xi^2=2\pi\mathrm{i} n/j,\qquad 1\le j\le K,\quad
 n\in\mathbb Z\setminus\{0\},\qquad |\xi|\le\sqrt{12/N}.}
\end{equation}
Both square roots are included. We have $2\pi|n|\le12L$, so the
list has $O_L(N)$ entries. Distinct points have separation at least
$c_L N^{-3/2}$. For unequal squares use
$|\xi^2-\eta^2|\ge2\pi/K^2$ and $|\xi+\eta|\le2\sqrt{12/N}$,
and for opposite roots use $|\xi|\ge\sqrt{2\pi/K}$.
Choose $R_N\in[\sqrt{10},\sqrt{11}]$ so that the circle
$|t|=R_N/\sqrt N$ stays at least $2N^{-4}$ away from the list.
The excluded intervals of actual radii have total length $O_L(N^{-3})$.
Denote the list in \eqref{polelist} by $\mathcal Z_N$ and define
\[
 \CopyFormula{D_N(t)=\prod_{\substack{\xi\in\mathcal Z_N\\
                    |\xi|<R_N/\sqrt N}}
             \frac{t-\xi}{2R_N/\sqrt N}.}
\]
It has modulus at most one throughout the outer disc.

We claim that whenever $|t|\le\sqrt{11.5/N}$ and the distance to the
list is at least $N^{-4}/3$, one has
\begin{equation}\label{productbound}
 \CopyFormula{|D_N(t)|\ge\mathrm{e}^{-O_L(N)},\qquad
 \prod_{j=1}^k|\phi(jt^2)|^{-1}\le\mathrm{e}^{O_L(N)}
             \quad(0\le k\le K).}
\end{equation}
Here is the distance estimate for both products. For fixed $n$ and
a fixed choice of root, the scaled points $\sqrt N\,\xi$ lie on a ray
with consecutive spacings at least $c_L/N$. This follows by
differentiating $\sqrt{2\pi |n|N/j}$ with respect to $j\le LN$.
In any sublist of size $p\ge1$ on this ray, the nearest distance to
$\sqrt N\,t$ is at least $N^{-7/2}/3$. The $r$-th nearest distance
is at least $(r-1)c_L/(2N)$ for $r\ge2$, since a disc of radius $s$
cuts a segment of length at most $2s$ on the ray. The product is
therefore at least
\[
 \CopyFormula{\frac{N^{-7/2}}3\left(\frac{c_L}{2N}\right)^{p-1}(p-1)!
       \ge \exp(-O_L(N)).}
\]
The last inequality holds uniformly for $p\le LN$, for example by
the bound $x^n/n!\le\e^x$ for $x\ge0$. There are only $O_L(1)$ such sublists,
and constant normalization factors cost at most $\exp(O_L(N))$.
This proves the bound for $D_N$ including repeated points.

For the second bound, divide $\phi(y)$ by the product of
$1-y/(2\pi\ii n)$ over $0<2\pi|n|\le12L$. The quotient is holomorphic
and bounded away from zero on $|y|\le11.5L$. Each removed factor
at $y=jt^2$ splits into two factors $1-t/\xi$, one per square root.
Roots outside \eqref{polelist} contribute factors of modulus at least
$1-\sqrt{11.5/12}$. For the other factors use
$|1-t/\xi|\ge|\sqrt N(t-\xi)|/\sqrt{12}$ and the sublist estimate.
This proves \eqref{productbound}.

\topic{Step 3. Bounds near the two circles.}
The hypotheses of \eqref{productbound} hold on discs of radius
$N^{-4}/4$ centered on the outer circle or on $\Gamma_N$, by the
choice of $R_N$ and the separation estimate. Since $b$ has order
$d-2$, throughout these discs we have
\[
 \CopyFormula{|f_{\tau,k}(t)|\le
       \frac{C^{k+1}}{k!}\,N^{-(d-2)k/2}\exp(O_L(N)).}
\]
The exponential weight in \eqref{Sseries} is bounded there for fixed
$L$. Cauchy's formula costs at most $r!(4N^4)^r$ for derivative $r$.
Thus the sums and their fixed derivatives on both circles have
modulus at most $\exp(O_L(N))$. More precisely, for every fixed $0<\beta\le L$,
\begin{equation}\label{outertail}
 \CopyFormula{\sum_{\beta N\le k\le K}|f_{\tau,k}^{(r)}(t)|
   \le\exp\big(-\tfrac{\beta d}{2}N\log N+O_{L,\beta,r}(N)\big).}
\end{equation}
Here $k!\ge(k/\e)^k$ supplies the part $-k\log N+O_{L,\beta}(N)$
of the exponent.

On $\Gamma_N$ the partial sums $S_{\tau,K}$ and $S_{\tau,N-1}$,
with their fixed derivatives, have the full expansions
$\widehat S_\tau$ and its derivatives. Indeed, for $k\le N/12$ we
have $\sqrt k\,|t|<1$. Cauchy's estimate \eqref{discder} bounds
the Taylor remainder after degree $p$ for derivative $r$ by
$C_r^{k+1}k^{(r+p+1)/2}|t|^{p+1}/k!$ for large $k$.
The omitted formal coefficients have factorially small tails.
For the remaining actual terms use \eqref{outertail} with
$\beta=1/12$. In particular both $S_{\tau,K}$ and $S_{\tau,N-1}$
tend uniformly to $\e^{a_0}\ne0$ on $\Gamma_N$ for either $\tau$.

\topic{Step 4. The three circles.}
At a listed point of multiplicity $p$ a summand has pole order
at most $p$. Its $r$-th derivative has pole order at most
$p+r\le(m+1)p$ for $r\le m$. Thus
\[
 \CopyFormula{W_N=D_N^{(m+1)D_P}\mathcal E_K}
\]
is holomorphic throughout the outer disc and on a neighborhood of
its boundary. In particular clearing poles does not require any
information about the zeros of $S_{0,K}$. Its outer maximum is at
most $\exp(O_L(N))$ by Step~3. Its inner maximum satisfies
\eqref{inner}. Apply Hadamard's three-circles theorem with radii
$1/\sqrt K$, $\sqrt{7/N}$ and $R_N/\sqrt N$. The weight of the
inner logarithmic maximum is
\[
 \CopyFormula{\theta_N=\frac{\log(R_N/\sqrt7)}{\log(R_N\sqrt L)}
       \ge\frac{\log(10/7)}{\log(11L)}.}
\]
Since $2\pi<7$, the intermediate disc contains $\Gamma_N$ for large
$N$. By the maximum principle and \eqref{productbound}, division by
$D_N^{(m+1)D_P}$ on $\Gamma_N$ costs at most $\exp(O_L(N))$.
Division by $S_{0,K}^M$ on the same circle costs a bounded factor.
Consequently
\[
 \CopyFormula{\log\max_{\Gamma_N}|P[\mathcal H_K]|
 \le -\gamma L\frac{\log(10/7)}{\log(11L)}\,N\log N+O_L(N).}
\]
Choose $L$ so that the coefficient of $-N\log N$ exceeds $T+1$,
then let $N$ grow with this $L$ fixed. This proves \eqref{forced}.
\end{proof}

\Needspace{8\baselineskip}
\begin{lemma}[The first pole]\label{firstpole}
For $\sigma\notin 2\mathbb Z$ the formal quotient $\widehat{\mathcal H}$
is differentially transcendental over $\K_t$.
\end{lemma}
\begin{proof}
Suppose a nonzero relation exists. Choose $P$ of least total degree
over $\K_t$ and take $m$ to be the highest derivative actually
present. Clear coefficient poles. The partial derivative $P_{Y_m}$
is a nonzero polynomial of smaller degree, so
\begin{equation}\label{separant}
 \CopyFormula{P_{Y_m}[\widehat{\mathcal H}]=c_*t^\nu+O(t^{\nu+1}),\qquad
           c_*\ne0,\quad \nu\ge0 .}
\end{equation}
Use Lemma~\ref{transfer} with $T=d$ and fix the resulting $L$.
Set $K=LN$ and
\[
 \CopyFormula{A_\tau=S_{\tau,N-1},\qquad \mathcal H_*=A_\sigma/A_0,\qquad
 T_\tau=S_{\tau,\lfloor3N/2\rfloor}-A_\tau,\qquad
 V_N=\frac{T_\sigma-\mathcal H_*T_0}{A_0}.}
\]
By the separation in Step~2 the closed disc bounded by $\Gamma_N$
contains only the point $t_N$ from \eqref{polelist}. None of the
denominator factors for $j<N$ vanishes there. The functions $A_\tau$
are holomorphic on this disc. Step~3 and the maximum principle
applied to their differences from Taylor polynomials give the same
asymptotic estimates throughout the disc, also for their derivatives.
In particular $A_0$ stays bounded away from zero and
\begin{equation}\label{atcenter}
 \CopyFormula{P_{Y_m}[\mathcal H_*](t_N)\sim c_*t_N^\nu .}
\end{equation}
For $N\le k\le\lfloor3N/2\rfloor$, only the factor with $j=N$ can
vanish at $t_N$, and it has a simple zero. Thus $V_N$ has at most
a simple pole in this disc.

In the following estimates write $U_N=N\log N$.
On $\Gamma_N$, \eqref{outertail} bounds $T_\tau$ and its derivatives
through order $m$ by $\exp(-dU_N/2+O_L(N))$. The omitted terms
past $\lfloor3N/2\rfloor$ satisfy the stronger bound
$\exp(-3dU_N/4+O_L(N))$. To see the effect of division put
$\Delta_\tau=S_{\tau,K}-A_\tau$. The exact identity
\[
 \CopyFormula{\mathcal H_K-\mathcal H_*=\frac{\Delta_\sigma-\mathcal H_*\Delta_0}{A_0}
       -\frac{(\Delta_\sigma-\mathcal H_*\Delta_0)\Delta_0}{A_0(A_0+\Delta_0)}}
\]
has a quadratic term bounded by $\exp(-dU_N+O_L(N))$.
The inverses of both denominators and their fixed derivatives are
uniformly bounded on the circle by Step~3. Thus, there and through
$m$ derivatives,
\begin{equation}\label{cutoff}
 \CopyFormula{\mathcal H_K=\mathcal H_*+V_N+O\big(\exp(-3dU_N/4+O_L(N))\big).}
\end{equation}
The Taylor estimate \eqref{estimate}, with
$u=\mathcal H_*$ and $v=V_N$, yields
\begin{equation}\label{linearize}
 \CopyFormula{P[\mathcal H_K]=P[\mathcal H_*]+\sum_{j=0}^m P_{Y_j}[\mathcal H_*]V_N^{(j)}
                 +O\big(\exp(-3dU_N/4+O_L(N))\big).}
\end{equation}
Only boundary values of $\mathcal H_K$ enter these estimates.

Let $\zeta=\exp(-2\pi\ii/N)$. We have
$\prod_{j=1}^{N-1}(1-\zeta^j)=N$ and
$(1-\e^{-Nt^2})'|_{t=t_N}=2Nt_N$. By \eqref{sk},
\begin{equation}\label{baseRes}
 \CopyFormula{R_N^*=\mathop{\rm Res}_{t=t_N}s_N(t)
    =\frac{a(t_N)^N(1-\zeta)^N\mathrm{e}^{-h_N N^2/4}}{2t_N N^2},
 \qquad
 |R_N^*|=\exp(-dU_N/2+O(N)).}
\end{equation}
Here $\asymp$ denotes upper and lower bounds by positive constant
multiples, independently of $N$. The magnitude follows from $|a(t_N)|\asymp N^{-(d-2)/2}$ and
$|1-\zeta|\asymp N^{-1}$. For $0\le l\le\lfloor N/2\rfloor$,
cancelling the common pole gives
\begin{equation}\label{resratio}
 \CopyFormula{\frac{\mathop{\rm Res}_{t=t_N}s_{N+l}}{R_N^*}
 =(-1)^l\frac{a(t_N)^l(1-\zeta)^l\mathrm{e}^{-h_Nl^2/4}}
                  {\prod_{j=1}^l(1-\zeta^j)} .}
\end{equation}
Here $\exp(-h_N Nl/2)=(-1)^l$. Since
$|1-\zeta^j|=2\sin(\pi j/N)\ge4j/N$ for $j\le N/2$, the ratio
is bounded by $C^l/l!$ and tends to $(-a_0)^l/l!$ for fixed $l$.
The weights $\e^{\tau(N+l)h_N/2}$ stay bounded for fixed $\tau$
and tend to $\e^{\pi\ii\tau}$ for fixed $l$. Dominated convergence
gives $\mathop{\rm Res}_{t_N}T_\tau/R_N^*\to\e^{\pi\ii\tau-a_0}$.

The estimates on the short sums already give
$A_\tau(t_N)\to\e^{a_0}$ by the maximum principle.
Thus $\mathcal H_*(t_N)\to1$, and we obtain
\begin{equation}\label{nonvanish}
 \CopyFormula{\frac{\mathop{\rm Res}_{t_N}V_N}{R_N^*}
      \longrightarrow (\mathrm{e}^{\pi\mathrm{i}\sigma}-1)\mathrm{e}^{-2a_0}\ne0.}
\end{equation}
This includes $a_0=0$ for $d>2$.

Integrate \eqref{linearize} counterclockwise against
$(t-t_N)^m\,dt/(2\pi\ii)$. The constant term in this expansion,
$P[\mathcal H_*]$, is holomorphic. Each $V_N^{(j)}$ for $j<m$ has
pole order at most $j+1\le m$, so its contribution also vanishes.
For $j=m$ the coefficient of $(t-t_N)^{-m-1}$ in $V_N^{(m)}$
is $(-1)^m m!$ times the residue of $V_N$. Hence
\begin{align}
 \CopyFormula{\frac1{2\pi\mathrm{i}}\int_{\Gamma_N}(t-t_N)^mP[\mathcal H_K]\,dt}&\CopyFormula{=(-1)^m m!\,P_{Y_m}[\mathcal H_*](t_N)\mathop{\rm Res}_{t_N}V_N}\notag\\[-2pt]
 &\CopyFormula{\quad +O\big(\exp(-3dU_N/4+O_L(N))\big).}\label{extract}
\end{align}
The length and the weight only reduce the displayed error.
By \eqref{atcenter}, \eqref{baseRes} and \eqref{nonvanish} the main
term has modulus $\exp(-dU_N/2+O(N))$. The factor $|t_N|^\nu$
costs only $O(\log N)$ in the logarithm. The error is therefore
negligible, whereas \eqref{forced} bounds the integral by
$N^{-4(m+1)}\exp(-dU_N)$. This contradiction proves the lemma.

\end{proof}

\subsection{Even shifts and the application to \texorpdfstring{$\Av(4123,4231,4312)$}{Av(4123,4231,4312)}}
\begin{proof}[Proof of Theorem~\ref{ram}]
Lemmas~\ref{asympt} and~\ref{firstpole} give the conclusion for
$\sigma\notin2\mathbb Z$, in particular for $\sigma=1$.
The zero limit in \eqref{nonvanish} for even shifts prevents the
same argument from giving a lower bound there. To recover these
shifts write $F_j^*=\A_q(q^j x)$ for integral $j$. The functional
identity for $\CopyFormula{\mathcal{A}_q}$ used in Proposition~\ref{airy} gives
\[
 \CopyFormula{F_{j+2}^*=\frac{F_{j+1}^*-F_j^*}{q^{j+1}x}.}
\]
For $j\ge0$ write $F_j^*=\alpha_j F_0^*+\beta_j F_1^*$ with
$\alpha_j,\beta_j\in\mathcal M_1$ given by the same recurrence,
starting with $(\alpha_0,\beta_0)=(1,0)$ and
$(\alpha_1,\beta_1)=(0,1)$. As $q\to1$,
\[
 \CopyFormula{\beta_{2r}\sim(-1)^{r-1}r x^{-r}\quad(r\ge1),\qquad
 \beta_{2r+1}\sim(-1)^r x^{-r}\quad(r\ge0).}
\]
Indeed $\beta_2=1/(qx)$. Subtracting the estimates at $2r+1$ and
$2r$ gives the coefficient $(-1)^r(r+1)$ after division by
$q^{2r+1}x$. In the next subtraction the term at $2r+1$ dominates
because $x^{-1}\to0$. This proves both estimates by induction.
Thus $\beta_j\ne0$ for all $j\ge1$, and
$\mathcal R_{j,x}=\alpha_j+\beta_j\mathcal R_{1,x}$ is
differentially transcendental. For negative integers $j$ use
$\mathcal R_{j,x}=1/\mathcal R_{-j,q^j x}$, since $q^j x$ retains
the same pole order. This finishes the proof.
\end{proof}

\begin{proof}[Completion of the proof of Theorem~\ref{main}]
For $D$, Proposition~\ref{airy} gives
\[
 \CopyFormula{F_D\left(\frac{q}{(1+q)^2}\right)=\frac{1-w}{v-u w},\qquad
 w=q(1-\mathcal R_{1,c}),\qquad c=\frac{q}{(1+q)(1-q)^2}.}
\]
Here $u=q/(1+q)$ and $v=1/(1+q)$. The substitution in $w$ is
invertible over $\C(q)$ since $u-v$ is not identically zero.
The right-hand side gives a meromorphic continuation from $q=0$
through $|q|<1$ by normal convergence of the Ramanujan series on
compact subsets. If $\CopyFormula{F_D}$ were DA over $\C(z)$, the rational change
of variable and this fractional linear transformation would make
$\mathcal R_{1,c}$ DA over $\C(q)$. The resulting meromorphic
identity would persist in the part of the disc near $1$.
This contradicts Theorem~\ref{ram} with $d=2$. Section~\ref{sec:jumps}
proved the assertions for $A$ and $C$.
\end{proof}

\par\medskip
\Needspace{5\baselineskip}
\pdfbookmark[1]{Declaration of generative AI use}{ai}
\topic{Declaration of generative AI use.}
The authors used generative AI to explore proof strategies, derive
and check mathematical arguments, search the literature, develop and
test code, and draft and revise the manuscript. The authors take
responsibility for the mathematical claims, references and text.

\pdfbookmark[1]{References}{refs}
\end{document}